%% file: main.tex
\documentclass[11pt,a4paper]{article}

\usepackage[a4paper,
            top=2.5cm, bottom=2.5cm,
            left=2.5cm, right=2.5cm]{geometry}

\usepackage[T1]{fontenc}
\usepackage[utf8]{inputenc}
\usepackage{lmodern} 
\usepackage{microtype} 
\usepackage{amssymb}
\usepackage{amsthm}
\usepackage{mathtools}
\usepackage{bm}
\usepackage{graphicx}
\usepackage{booktabs}
\usepackage{tabularx}
\usepackage{multirow}

\usepackage{tikz}
\usetikzlibrary{shapes,arrows,positioning,fit,decorations.pathreplacing}

\usepackage{algorithm}
\usepackage{algpseudocode}

\usepackage[colorlinks=true,
            linkcolor=black,
            citecolor=blue!70!black,
            urlcolor=blue!70!black]{hyperref}
\usepackage{cleveref}
\usepackage[acronym]{glossaries}
\usepackage{todonotes}
\usepackage{lineno}
\usepackage{titlesec}
\usepackage{authblk}
\usepackage{stmaryrd}

\theoremstyle{definition}\newtheorem{definition}{Definition}

\input{glossary}

\begin{document}

\title{Nonlinear Multiscale Spectral Generalized Finite Element Method
  with Applications to Aerospace Composites}

\author[1]{Jean B\'{e}n\'{e}zech}
\author[2,*]{Anne Reinarz}
\author[3]{Linus Seelinger}
\author[4]{Chupeng Ma}
\author[5]{Robert Scheichl}
\author[6]{Richard Butler}

\affil[1]{\normalsize Dept.~Material and Structures, ONERA, Universit\'{e} Paris-Saclay, Ch\^{a}tillon, France}
\affil[2]{\normalsize Department of Computer Science, Durham University, UK}
\affil[3]{\normalsize Pasteur Labs, USA}
\affil[4]{\normalsize Department of Mathematics, Great Bay University, Dongguan, China}
\affil[5]{\normalsize Institute for Mathematics \& IWR, Heidelberg University, Germany}
\affil[6]{\normalsize Department of Mechanical Engineering, University of Bath, UK}
\affil[*]{\normalsize Corresponding author: \href{mailto:anne.k.reinarz@durham.ac.uk}{anne.k.reinarz@durham.ac.uk}}

\date{}
\maketitle
\thispagestyle{empty}

\begin{abstract}
We present an extension of the multi-scale spectral generalized finite element method (MS-GFEM), originally introduced by Babuska \& Lipton (\emph{Multiscale Model.~Simul.}~\textbf{9}, 2011) for linear problems, to efficiently solve large-scale nonlinear problems in composite structures, without relying on any scale separation assumptions. The method constructs a high-quality coarse approximation space by solving local generalized eigenproblems within A-harmonic subspaces across subdomains. We extend MS-GFEM to include nonlinear behaviour, such as geometric nonlinearities for large displacements and cohesive zones to model inter-ply decohesion in aerospace components. The %\gls{NLMS-GFEM} 
nonlinear MS-GFEM framework is integrated into an inexact Newton-Raphson solver using a two-scale strategy: the coarse space is updated at each load step and held fixed during the inner nonlinear iterations. To solve the full problem efficiently, a two-level, restricted additive Schwarz (RAS) domain decomposition method is used. It combines local subdomain solves with the global coarse approximation. %Old: This enables a robust, scalable, and parallel resolution of nonlinear problems with over two million degrees of freedom in just a few hours, without requiring prior knowledge of a domain decomposition or the position of nonlinearities.
This reduces a nonlinear problem with over two million degrees of freedom to a global coarse problem $\sim$200 times smaller, solved alongside independent local problems of a few thousand DoF each. This enables a robust, scalable and parallel solution in just a few hours, without requiring prior knowledge of a domain decomposition or the position of nonlinearities.
\end{abstract}

\input{main_content}

\end{document}

%% file: glossary.tex
\newacronym{HPC}{HPC}{High Performance Computing}
\newacronym{DUNE}{DUNE}{Distributed and Unified Numerics Environment}
\newacronym{GEVP}{GEVP}{generalized eigenvalue problem}
\newacronym{MS-GFEM}{MS-GFEM}{Multi-scale Spectral Generalized Finite Element Method}
\newacronym{NLMS-GFEM}{NLMS-GFEM}{Nonlinear Multiscale Spectral Generalized Finite Element Method}
\newacronym{GenEO}{GenEO}{Generalized Eigenproblems in the Overlaps}
\newacronym{FE}{FE}{finite element}
\newacronym{FEM}{FEM}{finite element method}
\newacronym{DoF}{DoF}{degrees of freedom}
\newacronym{PDE}{PDE}{partial differential equation}
\newacronym{LMOR}{LMOR}{localized model order reduction}
\newacronym{UMFPACK}{UMFPACK}{Unsymmetric MultiFrontal PACKage}
\newacronym{DD}{DD}{Domain Decomposition}
\newacronym{PoU}{PoU}{partition of unity}
\newacronym{RASP}{RASP}{Restricted Additive Schwarz Preconditionner}
\newacronym{RASPEN}{RASPEN}{Restricted Additive Schwarz Preconditioned Exact Newton}
\newacronym{RAS}{RAS}{Restricted Ahdditive Schwarz}
\newacronym{INR}{INR}{Incomplete Newton-Raphson}
\newacronym{BC}{BCs}{Boundary Conditions}

%% file: main_content.tex
\section{Introduction}

Aerospace composites are composed of carbon fibers with diameters below 10 µm, arranged in anisotropic, unidirectional layers known as plies. These plies are stacked and bonded with resin to form meso-scale laminates exhibiting architectured, heterogeneous properties. Millimeter-scale laminates in turn build macro-scale components ranging from tens of centimeters to several meters. Finally, multiple components are assembled—often by welding—to create complex structures such as airplane fuselages.
The macro-scale behavior of such a fuselage is strongly linked to the behavior at each of the lower scales. That clearly includes the macro-scale interfaces between components and large-scale phenomena like buckling. However, interfaces between plies (meso-scale) and even nonlinear failure of fibers (micro-scale) can have a significant impact on the global structural response. The range of scales and the variety of nonlinear behaviors present a challenge to aerospace engineering design and certification and push the boundaries of current numerical methods.

A widely used approach for multi-scale modeling of composite structures is computational homogenization~\cite{feyel2000fe2, miehe1999computational, weinan2003heterogeneous,geers2010multi}. This approach relies on a clear separation of scales and involves identifying representative micro- or meso-structures to derive effective macroscopic properties that approximate the influence of small-scale behavior. Thus, by design, homogenization methods are limited in their ability to capture interactions across scales accurately. The assumption of scale separation does not apply to our application: manufacturing-induced material defects or inhomogeneities can lead to intricate couplings between meso- and macro-scale phenomena.

In the absence of scale separation, 
the full problem must be modeled and solved directly at the fine scale. Discretizing the weak form of the governing equations using the \gls{FE} method %finite element method 
reduces the problem to solving a sparse linear system of equations arising from the assembly of the stiffness matrix and load vector. When applied to entire structural components, this results in systems with tens of millions of degrees of freedom. The inherent anisotropy and heterogeneity of composites lead to severely ill-conditioned stiffness matrices and the sheer size of these problems renders direct solvers impractical, necessitating the use of iterative ones. To ensure efficiency and convergence, these solvers must be equipped with robust preconditioners.

Algebraic multigrid (AMG) methods are widely used as efficient and scalable preconditioners for solving large sparse linear systems arising in \gls{FE} discretizations \cite{boomerAMG}. Unlike geometric multigrid, AMG does not require a hierarchy of meshes; instead, it constructs the multilevel hierarchy directly from the system matrix. However, their performance can deteriorate in the presence of strong anisotropies, heterogeneities, or complex coupling between degrees of freedom—conditions often encountered in nonlinear or multi-scale composite models \cite{butler2020high}.

\gls{DD} preconditioners~\cite{toselli2004domain,dolean2015introduction}
%dolean2012analysis,gander2015analysis} 
partition the %finite element 
domain into overlapping or non-overlapping subdomains, enabling parallel computation across subdomains. In non-overlapping methods, subproblems are completely decoupled and interact only through an interface problem constructed from subdomain boundary \glspl{DoF}, typically via a Schur complement formulation~\cite{FARHAT1994FETI,
gosselet2006non}. In contrast, overlapping Schwarz methods~\cite{schwarz1869ueber,toselli2004domain} enforce solution continuity by exchanging information within the overlapping regions, where \glspl{DoF} are shared across multiple subdomains. Among the Schwarz-type methods surveyed in~\cite{gander2008schwarz, dolean2015introduction}, the Restricted Additive Schwarz (RAS)~\cite{cai1999restricted} achieves a particularly favorable trade-off between convergence rate and parallel efficiency by limiting communication across overlapping subdomains.
%However, as stated by [Gander], an optimized version of \gls{RAS} based on coarse grid correction would achieve even better convergence properties.
%[[ + Partition of Unity method ?]]
%
Scalability of overlapping Schwarz preconditioners relies on introducing a global coarse space \cite{toselli2004domain}. %~\cite{heinlein2022fully}.
% \todo{empty citation} 
The \gls{GenEO} framework~\cite{spillane2014abstract} constructs an effective spectral coarse space via per-subdomain generalized eigenproblems. The effectiveness of \gls{GenEO} for large composites was demonstrated by Reinarz et al.~\cite{reinarz2018dune}.

Recent work by Ma and Scheichl has shown that the \gls{GenEO} coarse space, with suitable modifications, can serve as a multiscale model order reduction space~\cite{ma2021error, ma2022novel}, akin to the multiscale spectral generalized finite element method (MS-GFEM) proposed by Babuška and Lipton~\cite{babuska2011optimal}. Crucially, the global approximation error is fully controlled by the local approximation errors, which are rigorously proved to decay nearly exponentially. These favorable properties rely on a suitable definition of the local eigenproblems on A-harmonic subspaces and on an oversampling technique. More recently, MS-GFEM has been used as an iterative solver with superior computational efficiency~\cite{strehlow2024fast}, which leads to a two-level RAS preconditioner with the MS-GFEM coarse space. In previous work~\cite{benezech2024scalable}, we presented the first large-scale application of MS-GFEM to realistic composite aero-structures within the linear elastic setting. This work aims to extend the approach to the nonlinear setting.

% Ongoing work theoretically demonstrates the convergence of a RAS preconditioner using the coarse approximation space from \gls{MS-GFEM}, building a spectral \gls{RASP}.

There are several approaches that combine \gls{DD} methods with Newton-Raphson solvers for nonlinear problems. Since Newton steps are usually computationally intensive, especially in a parallel setting, convergence can be taken to a prescribed tolerance at each iteration, as in the inexact Newton method~\cite{dembo1982inexact}. Newton-Krylov methods, which couple inexact Newton with Krylov solvers (e.g., CG, GMRES, MINRES) applied to the preconditioned tangent problem, are commonly used alongside Schur or Schwarz preconditioners. Notable examples include the balancing domain decomposition (BDD) method \cite{bordeu2009balancing},  FETI \cite{pebrel2008nonlinear, negrello2016substructured}, GenEO-FETI~\cite{spillane2013solving} and FETI-DP~\cite{klawonn2014nonlinear}, all based on Schur complements. Cai and Keyes proposed the ASPIN method~\cite{cai2002non,cai2002nonlinearly}, using a nonlinear additive Schwarz preconditioner with the inexact Newton method. Dolean et al.~\cite{dolean2016nonlinear} provided an in-depth analysis of ASPIN’s convergence and compared it to the related exact Newton solver RASPEN. Additionally, the LaTIn method \cite{ladeveze2007mixed} offers a concurrent alternative to Newton-Krylov approaches, relying on mixed Schur and Schwarz preconditioners.

% Composite materials have always driven the development of nonlinear parallel methods~\cite{saavedra2012multiscale}. In general, those methods have been applied to rather simple composite geometry [] and also showed a dependency on the choice of domain decomposition [].

% \todo[inline]{
% (Brune, Composing Scalable Nonlinear Algebraic Solvers)
% Handbook – GFEM Strouboulis
% GFEMgl (Kim, Duarte)
% *Kim, Duarte: A generalized finite element method with global-local enrichment functions for confined plasticity problems*
% GFEM approach differs in the choice of the shape function and definition of the global coarse/approximation space
% XFEM: Belytschko, Gracie and Ventura: A review of extended/generalized finite element methods for material modeling
% }

% \subsection{DUNE}
% Dune paragraph introducing DUNE and dune-composites

%\subsection{Contribution of the paper}

In this paper, we propose an alternative approach based on the MS-GFEM coarse space. We have demonstrated that this coarse space construction is both parallel and scalable, and that its approximation properties yield highly accurate results for linear elasticity problems~\cite{benezech2024scalable}. Within an inexact Newton framework with two-level restricted additive Schwarz preconditioner, we extend the approach to the \gls{NLMS-GFEM} for which we show similarly impressive results. To demonstrate its robustness and efficiency we model nonlinear behaviour of large-scale aerospace composites under complex loading, incorporating large displacement (geometric nonlinearities) and (nonlinear) cohesive behaviour. To reduce computational costs, we employ an inexact Newton-Raphson (INR) scheme that solves nonlinearities locally while maintaining a linearized coarse approximation at each Newton iteration. The methods are implemented in dune-composites, a module of the \gls{DUNE} framework~\cite{DUNE}.

%We propose a novel parallel approach to solve large and nonlinear multi-scale \gls{PDE}s. In contrast to ASPIN, our approach does not necessitate solving the tangent problem at a fine scale. Instead, the low-dimensional MS-GFEM space offers a very good approximation to the fine-scale solution. We avoid frequent and costly recomputations of the \gls{MS-GFEM} space using an incomplete Newton scheme.

%We demonstrate robustness and parallel scalability in a large and complex nonlinear problem in aerospace composites. The model accounts for both meso-scale cohesive behavior and macro-scale buckling, as well as their interactions. This multi-scale composite context has already been used to illustrate nonlinear parallel approaches~\cite{cresta2007nonlinear, saavedra2012multiscale}, but they have been applied to rather simple composite geometries and showed a dependency on the choice of domain decomposition. Since our approach is not based on scale separation, it is largely independent of choices in domain decomposition, enabling the simulation of novel composite designs with complex geometry at both meso- and macro-scale. It also accounts for material abnormalities or defects.

%We test the method on composite nonlinearities in popular benchmarks, demonstrating its advantages over explicit Newton methods in commercial industry standard software. Our implementation enhances the capabilities of the \gls{DUNE} software, and in particular the dune-composites module.

%\todo[inline]{Plan of the paper. AR: I've had a go, Jean, please double check}
We begin by introducing the standard \gls{FE} method for linear elasticity along with the MS-GFEM multiscale model in Section~\ref{sec:parallel_method}. Building on this, we present an iterative solver based on a two-level restricted additive Schwarz (RAS) method. In Section~\ref{sec:nonlinear}, we extend these methods to handle nonlinear behavior, with a focus on those found in aerospace composites, such as large displacement and cohesive zone effects. In  Section~\ref{sec:numres}, we validate the proposed approach by applying it to several benchmark problems and finally demonstrate its effectiveness and efficiency on a realistic aerospace composite structure—a C-section-shaped spar.

\section{MS-GFEM for linear elasticity} \label{sec:parallel_method}

While the \gls{NLMS-GFEM} developed in this work is a general framework applicable to a broad class of PDEs, we focus on elasticity problems for demonstration purposes. As a foundation, we first present the \gls{MS-GFEM} approach for linear elasticity, following the formulation in~\cite{benezech2024scalable}. In addition, we introduce an iterative variant of MS-GFEM, which is employed for practical computations throughout the paper.

\subsection{Problem formulation}\label{sec:formulation-lin-el}

In this subsection, we present the standard \gls{FE} approximation for the linear elasticity equations. Let $\Omega\subset \mathbb{R}^3$ be a bounded Lipschitz domain representing a composite structure. We assume that the boundary $\Gamma$ of $\Omega$ is subdivided into two disjoint subsets $\Gamma_D$ and $\Gamma_N$ such that $\Gamma=\overline{\Gamma_{D}}\cup\overline{\Gamma_{N}}$, and let ${\bf n}$ is the unit outward norm to $\Gamma$. We seek a vector-valued displacement ${\bf u}({\bf x}): \Omega \rightarrow \mathbb R^3$ such that
\begin{equation}\label{eq:linear_elasticity}
\left\{
\begin{array}{lll}
 -{\rm div}({\bm \sigma}({\bf u})) = {\bf f}\,\quad &{\rm in}\;\, \Omega, \\[1mm]
  \;\,\qquad \quad \quad\,  {\bf u} = {\bf w}\quad \,&{\rm on}\;\,\Gamma_{D},\\[1mm]
  \qquad \;\; {\bm \sigma}({\bf u}){{\bf n}} = {\bf g}  \quad \,&{\rm on}\;\,\Gamma_{N}.
\end{array}
\right.
\end{equation}
Here, ${\bf w}: \Gamma_D \rightarrow {\mathbb R}^{3}$ and ${\bf g}: \Gamma_N \rightarrow {\mathbb R}^{3}$ are the prescribed Dirichlet and Neumann boundary data, ${\bf f}({\bf x}): \Omega \rightarrow \mathbb R^3$ is the body force per unit volume, and ${\bm \sigma} = (\sigma_{ij})$ is the Cauchy stress tensor, linked to the infinitesimal strain tensor ${\bm \epsilon}({\bf u}): = \frac12 \big(\nabla {\bf u} + \nabla {\bf u}^{\top}\big)$ via the generalized Hooke's law ${\bm \sigma}({\bf u}) = {\bf C}:{\bm \epsilon}({\bf u})$.  Let
\begin{equation*}
 V_{D}:= \big\{{\bf v}\in H^1(\Omega;\mathbb{R}^{3}) : {\bf v} = {\bf 0}\quad \text{on}\;\;\Gamma_D  \big\}, 
\end{equation*}
be the function space of vector valued functions that vanish on $\Gamma_D$. The weak formulation of problem \eqref{eq:linear_elasticity} is then defined by: Find ${\bf u}\in H^1(\Omega;\mathbb{R}^{3})$ with ${\bf u} = {\bf w}$ on $\Gamma_D$ such that
\begin{equation}
\label{weak_form}
\begin{split}
    a&({\bf u}, {\bf v}) = b({\bf v}) \quad \forall \mathbf{v} \in V_{D}, \\[2mm]
    \text{where} \quad a&({\bf u}, {\bf v}) := \int_\Omega \sum_{i,j}\sigma_{ij}({\bf u})\epsilon_{ij}({\bf v}) \,dx,  \\
    \text{and} \quad  b&({\bf v}):=\int_{\Gamma_{N}} \mathbf{g}\cdot{\bf v}\,ds + \int_\Omega \mathbf{f}\cdot\mathbf{v}\, dx.
\end{split}
\end{equation}
We discretize the variational problem \eqref{weak_form} using
conforming FEs on a mesh $\mathcal T_h$ of $\Omega$, e.g. piecewise linear or
quadratic serendipity elements. Let $V_h
\subset H^1(\Omega;\mathbb{R}^{3})$ and $V_{h,D} \subset V_D$ be the
FE spaces and denote by
 $\{ {\bm \phi}_1,\cdots,   {\bm \phi}_{N}  \}$
the standard nodal basis of $V_{h,D}$.
To handle the nonzero Dirichlet boundary condition, we introduce a function ${\bf u}_{h,{\bf w}}\in V_h$ that satisfies ${\bf u}_{h,{\bf w}} = {\bf w}_{h}$ on $\Gamma_{D}$, where ${\bf w}_{h}$ denotes an approximation of ${\bf w}$. The standard FE approximation of problem \eqref{weak_form} reads: Find ${\bf u}_h = {\bf u}_{h,{\bf w}} + \widetilde{\bf u}_{h}$, where $\widetilde{\bf u}_{h}\in V_{h,D}$, such that
\begin{equation}\label{eqn:FE_approximation}
a(\widetilde{\bf u}_h,{\bf v}_h) = \widetilde{b}({\bf v}_h):=b({\bf v}_h)-a({\bf u}_{h,{\bf w}}, {\bf v}_h) \quad \forall{\bf v}_h \in V_{h,D}.
\end{equation}
Equation \eqref{eqn:FE_approximation} can be written as a symmetric positive-definite (spd) system of algebraic equations:
\begin{equation}\label{eqn:fe_matrix_system}
{\bf K}{\bf \tilde{u}} = {\bf \tilde{b}} \quad \mbox{where} \quad {\bf K} \in \mathbb R^{N \times N} \quad \mbox{and} \quad {\bf \tilde{b}} \in \mathbb R^{N},
\end{equation}
where ${\bf K} = (K_{ij})$ is the global stiffness matrix given by $K_{ij} = a({\boldsymbol \phi}_i, {\boldsymbol \phi}_j)$ and $\tilde{b}_i = \tilde{b}({\bm \phi}_i)$. 

In the following, we denote by $a_{\omega}(\cdot,\cdot)$ and $\widetilde{b}_{\omega}(\cdot)$ the local bilinear forms and functional formed by restricting the integrals in $a(\cdot,\cdot)$ and $\widetilde{b}(\cdot)$ to a subset $\omega$ of $\Omega$.

\subsection{\gls{MS-GFEM} framework}

\begin{figure}
    \centering
    \includegraphics[width=0.7\linewidth]{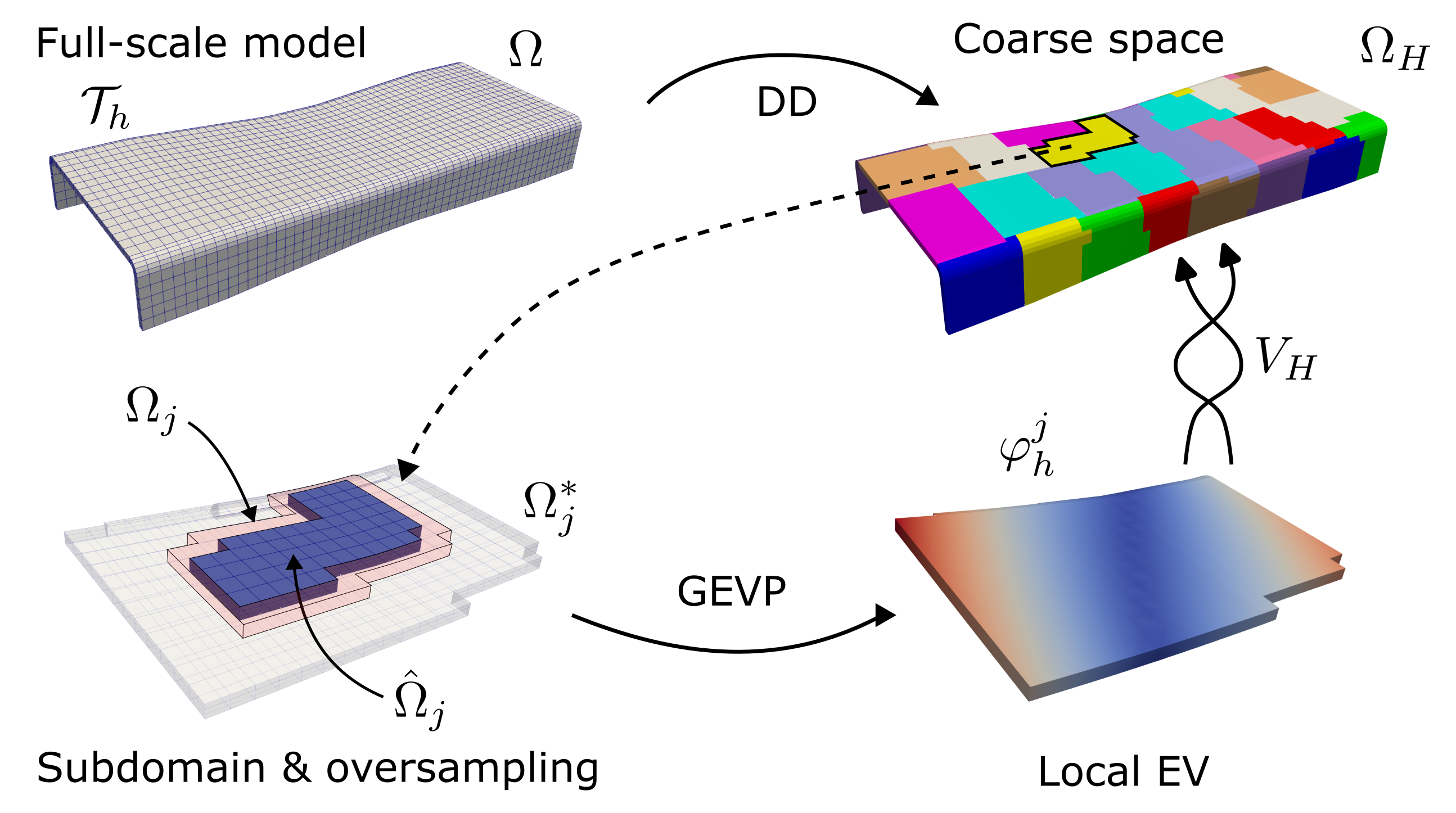}
    \caption{Schematic of the MS-GFEM framework.}
    \label{fig:msgfem}
\end{figure}

In this subsection, following \cite{benezech2024scalable}, we present MS-GFEM as a multiscale model reduction method applied to the discrete system \eqref{eqn:fe_matrix_system}. To this end, we first divide the computational domain $\Omega$ into a set of non-overlapping subdomains $\hat{\Omega}_j$, $j=1,\cdots,M$, which are then extended by adding several layers of elements to create an overlapping decomposition $\{{\Omega}_j\}_{j=1}^N$ as seen in Figure~\ref{fig:msgfem}. Moreover, we define the following local \gls{FE} spaces:
\begin{equation}\label{eq:local_FE_spaces}
\begin{split}
 V_{h,D}(\Omega_j) &= \big\{v |_{\Omega_j} : v \in V_{h,D}\big\}, \\
V_{h,0}(\Omega_j) &= \big\{v\in V_{h,D}(\Omega_j): v = 0\;\;\text{on}\;\;\partial \Omega_j\cap   \Omega\big\}. 
\end{split}
\end{equation}
Here $V_{h,D}(\Omega_j)$ is the restriction of $V_{h,D}$ to ${\Omega}_j$, and $V_{h,0}(\Omega_j)$ consists of FE functions that vanish both on the external Dirichlet boundary and on the interior boundary of $\Omega_j$. Next we introduce a Partition of Unity (PoU) in terms of operators. Let $\Xi_j: V_{h,D}(\Omega_j)\rightarrow  V_{h,0}(\Omega_j)$, $1\leq j\leq M$, be a set of linear operators such that
\[
\sum_{j=1}^{M}R_{j}^{\top}\Xi_{j}(v|_{\Omega_j}) = v\quad \forall v\in V_{h,D},
\]
where $R_j^\top : V_{h,0}(\Omega_j) \rightarrow V_{h,D} $ denotes the prolongation operator defined as the extension of a function in $V_{h,0}(\Omega_j)$ by zero. A detailed construction of the PoU is given in \cite[Section 4.2]{benezech2024scalable}. 

To construct MS-GFEM, we further introduce a set of oversampling
domains $\{\Omega^{\ast}_j :\Omega_j\subsetneq
\Omega_j^{\ast}\}_{j=1}^{M}$ that are formed by enlarging the
subdomains $\{\Omega_j \}_{j=1}^{M}$ as above. Let
$V_{h,D}(\Omega_j^{\ast})$ and $V_{h,0}(\Omega_j^{\ast})$ be defined
following \eqref{eq:local_FE_spaces}, and introduce
% . Moreover, we define
the following elasticity-harmonic space:
\begin{equation}
W_{h}(\Omega_j^{\ast}) = \big\{u\in V_{h,D}(\Omega_j^{\ast}): a_{\omega_j^{\ast}}(u,v)=0\quad\forall v\in  V_{h,0}(\Omega_j^{\ast})  \big\}.    
\end{equation}
On each oversampling domain $\Omega_j^{\ast}$, we solve a local
  BVP and a local eigenproblem:
Find ${\bf u}_{h,j}^{p}\in V_{h,0}(\Omega^{\ast}_j)$ such that 
\begin{equation}
 a_{\Omega_j^{\ast}}({\bf u}_{h,j}^{p}, v_h) = \widetilde{b}_{\Omega^{\ast}_j}(v_h)\quad \forall v_h\in V_{h,0}(\Omega^{\ast}_j),   
\end{equation}
and find $\lambda\in \mathbb{R}$, $\varphi_h\in W_{h}(\Omega_j^{\ast})$ such that 
\begin{equation}
a_{\Omega^{\ast}_j}(\varphi_h, v_h)=  \lambda \,a_{{\Omega}^{\ast}_j}(\Xi_j ({\bf \varphi}_h|_{\Omega_j}), \Xi_j(v_h|_{\Omega_j}))\quad \forall  {v}_h \in W_{h}(\Omega_j^{\ast}).    
\end{equation}
In practical computations, it is often expensive to generate a basis for $W_{h}(\Omega_j^{\ast})$. To circumvent this, following \cite{benezech2024scalable}, we solve instead an equivalent eigenvalue problem in mixed formulation: Find $\lambda\in \mathbb{R}$, $\varphi_h\in V_{h,D}(\Omega_j^{\ast})$, $p_{h}\in V_{h,0}(\Omega_j^{\ast})$ such that for all $(v_h, \xi_h)\in V_{h,D}(\Omega^{\ast}_j) \times V_{h,0}(\Omega^{\ast}_j)$,
\begin{equation}\label{eqn:localEVP}
\begin{split}
a_{\Omega^{\ast}_j}(\varphi_h, v_h) + a_{\Omega^{\ast}_j}( v_h, p_h) &= \lambda \,a_{{\Omega}^{\ast}_j}(\Xi_j ({\bf \varphi}_h|_{\Omega_j}), \Xi_j(v_h|_{\Omega_j})),\\
a_{\Omega^{\ast}_j}( \varphi_h, \xi_h) &= 0.
\end{split}
\end{equation}
Let $\lambda^{j,k}$ and $\varphi_h^{j,k}$ be the $k$-th smallest eigenvalue and the corresponding eigenfunction of problem \eqref{eqn:localEVP}. We define a global particular function ${\bf u}_{h}^{p}$ and a coarse approximation space $V_{H}$ by pasting the local components together using the partition of unity as follows:
\begin{equation}
\begin{split}
{\bf u}_{h}^{p}:&= R_j^{\top} \sum_{j=1}^{M}\Xi_j ({\bf u}_{h,j}^{p}|_{\Omega_j}), \\
V_H :&= \texttt{span} \{ R_j^{\top} \Xi_j ( \varphi_{h}^{j,k} |_{\Omega_{j}} ) : k = 1, \ldots, m_{j}, \quad j = 1, \ldots, M\}.       
\end{split}
\end{equation}
We have $V_H\subset V_{h,D}$ and the dimension of $V_H$ is $m:=
m_1+\cdots+m_{M}$. The coarse approximation for problem
\eqref{eqn:FE_approximation} in $V_H$ is then defined as: Find $\widetilde{\bf u}_{H} \in  {\bf u}_{h}^{p}+ V_{H}$, such that 
\begin{equation}\label{eq:coarse_problem}
a(\widetilde{\bf u}_{H}, v) = \widetilde{b}(v) \quad  \forall v\in V_{H}.    
\end{equation}
In~\cite{benezech2024scalable}, it was shown that the relative error
in the energy norm between the coarse approximation $\widetilde{\bf
  u}_{H}$ and the fine-scale solution $\widetilde{\bf u}_{h}$ of
problem \eqref{eqn:FE_approximation} is bounded by a small
  (explicit) multiple of
$\big(\min_{j}\lambda^{j,m_j+1}\big)^{-1/2}$. Moreover, the local
eigenvalues \(\lambda^{j,k}\)  were proven to grow exponentially with respect to \(k\), which implies that only a small number of local basis functions are required to achieve high accuracy. 

\subsection{Iterative MS-GFEM}

Following \cite{strehlow2024fast}, we formulate MS-GFEM now as an
  iterative, two-level restricted additive Schwarz (RAS) method. To
do this, we need some notation. Given the local FE spaces
$V_{h,0}(\Omega_j^*)$, the coarse approximation space $V_H$, and the
partition of unity operators $\{ \Xi_{j}\}_{j=1}^{M}$ defined in the
preceding subsection, we denote by $\pi_j$ and $\pi_H$ the $a$-orthogonal projections of $V_{h,D}$ onto $V_{h,0}(\Omega_j^*)$ and $V_{H}$, respectively, i.e., for any $v\in V_{h,D}$,
\begin{equation}
 \begin{split}
a_{\Omega_j^{\ast}}(\pi_j(v),w) &= a(v,w) \quad \forall w \in V_{h,0}(\Omega_j^*),\\[1mm]
a(\pi_H(v),w) &= a(v,w) \quad \forall w \in V_{H}.
\end{split}   
\end{equation}
Moreover, we introduce the operators $\widetilde{\Xi}_{j}: V_{h,0}(\Omega_j^*)\rightarrow V_{h,0}(\Omega_j)$ ($1\leq j\leq M$) defined by 
$$\widetilde{\Xi}_{j}(v) = {\Xi}_{j}(v|_{\omega_i})$$
With these operators, we can define the following MS-GFEM map $G$:
    $$
     G: \;V_{h,D} \rightarrow V_{h,D},\quad    G(v) = \sum\limits_{j=1}^M R_{j}^{\top}\widetilde{\Xi}_{j} \pi_j(v) + \pi_H \Big( v - \sum\limits_{j=1}^M R_{j}^{\top}\widetilde{\Xi}_{j} \pi_j(v) \Big).
    $$
Now the iterative MS-GFEM method is defined by means of the operator~$G$. 
\begin{definition}[Iterative MS-GFEM] \label{iteration}
Let $\widetilde{\bf u}_{h}$ be the solution of problem \eqref{eqn:FE_approximation}. Given an initial guess ${\bf u}^0 \in V_{h,D}$, let the sequence $\{{\bf u}^j\}_{j \in \mathbb{N}}$ be defined by 
    \begin{equation} \label{richardson-iteration-equation}
        {\bf u}^{j+1} := {\bf u}^j + G\left(\widetilde{\bf u}_h - {\bf u}^j \right),\quad  j=0,1\cdots.
    \end{equation}
\end{definition}
Essentially, ${\bf u}^{j+1}$ is the MS-GFEM approximation $\widetilde{\bf u}_{H}$ with the modified boundary condition ${\bf u}^{p}_{h,i} = {\bf u}^{j}$ on $\partial \Omega_{i}^{\ast}$ for the local particular functions ${\bf u}^{p}_{h,i}$.

\begin{figure}[t]
    \centering
    \includegraphics[width=0.95\linewidth]{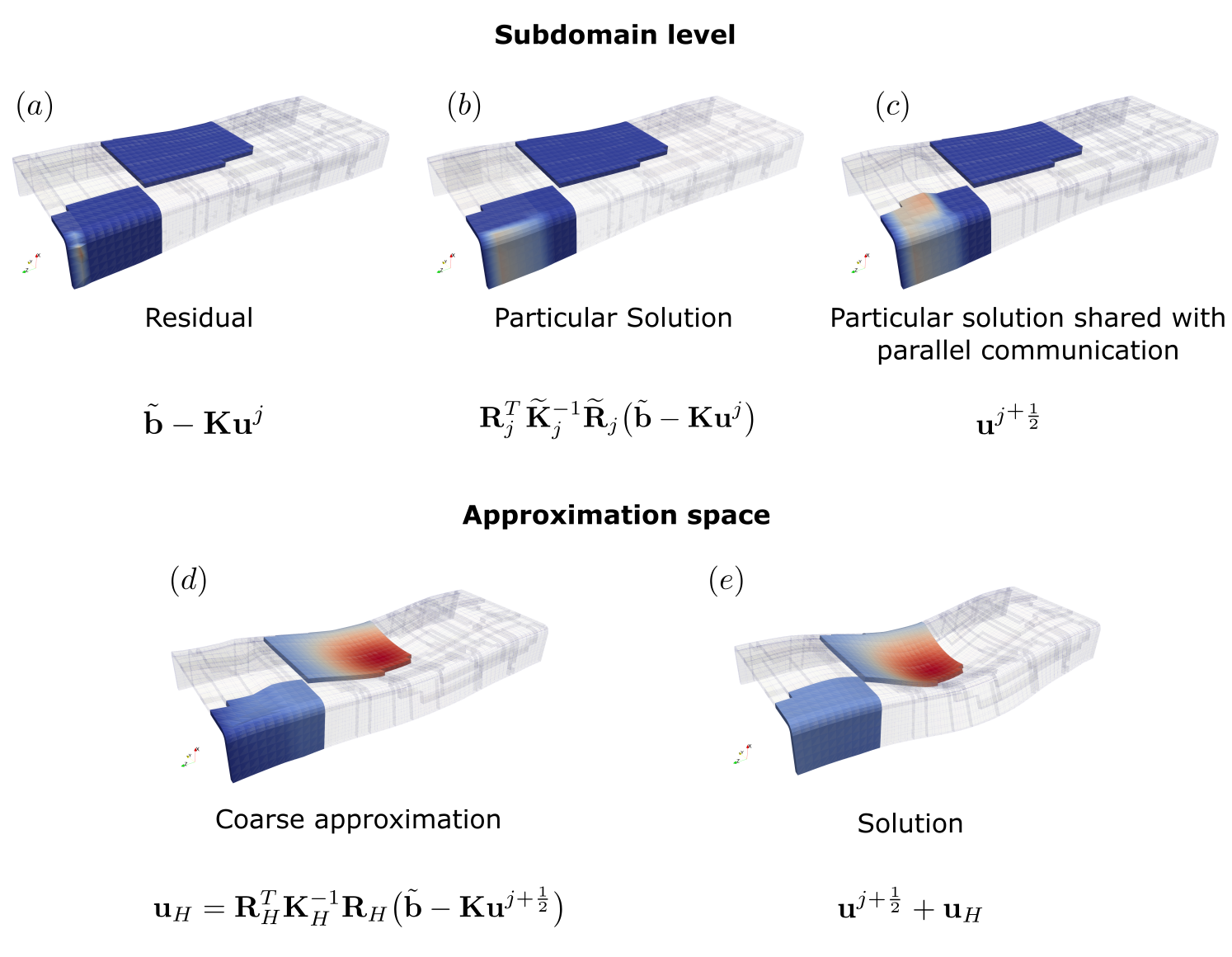}
    \caption{Two-level restricted additive Schwarz illustrated on a composites example.}
    \label{fig:RAS}
\end{figure}

Let ${\bf R}_j^T$ $(1\leq j\leq M)$ and ${\bf R}^{T}_H$ be the matrix representations of the zero extension $R_{j}^{\top}:V_{h,0}(\Omega_j) \rightarrow V_{h,D}$ and the natural embedding $V_H \rightarrow V_{h,D}$ with respect to the chosen bases of $V_{h,D}$ and $V_H$, respectively. Similarly, let $\widetilde{\bf R}_{j}^T$ and $\widetilde{\bm \Xi}_j$ be the matrix representations of the zero extension $V_{h,0}(\Omega^{\ast}_j) \rightarrow V_{h,D}$ and of the operator $\widetilde{\Xi}_{j}$, respectively. Recalling the linear system \eqref{eqn:fe_matrix_system} and denoting by
\begin{equation}\label{eq:local-global-matrices}
\widetilde{\bf K}_j = \widetilde{\bf R}_j {\bf K} \widetilde{\bf R}_j^T, \quad {\bf K}_H = {\bf R}_H {\bf K} {\bf R}_H^T,
\end{equation}
the iterative MS-GFEM
algorithm \eqref{richardson-iteration-equation} can be written in
matrix form as
%follows:
\begin{equation}\label{eq:mat_iterative_MSGFEM}
    {\bf u}^{j+1}:= {\bf u}^{j} + {\bf B}{\bf K}(\tilde{\bf u} -  {\bf u}^{j}) =  {\bf u}^{j} + {\bf B}(\tilde{\bf b} -  {\bf K}{\bf u}^{j}) ,
\end{equation}
where ${\bf B}$ denotes the two-level RAS preconditioner
\begin{equation} \label{preconditioner}
    {\bf B} := \Big(  \sum_{j=1}^{M} {\bf R}_j^T \widetilde{\bm \Xi}_j\widetilde{\bf K}_j^{-1} \widetilde{\bf R}_j \Big)
    + 
    \big({\bf R}_H^T {\bf K}_H^{-1} {\bf R}_H \big) 
    \Big( {\bf I} - {\bf K}\sum_{j=1}^{M} {\bf R}_j^T \widetilde{\bm \Xi}_j\widetilde{\bf K}_j^{-1} \widetilde{\bf R}_j\Big).
  \end{equation}
Thus, the iterative MS-GFEM is a two-level hybrid RAS method with the MS-GFEM coarse space. We refer to \cite{strehlow2024fast} for a rigorous convergence analysis of this method. In practice, the algorithm \eqref{eq:mat_iterative_MSGFEM} is executed in two steps:\vspace{-2ex}
\begin{equation}\label{eq:two-step-algorithms}
    \begin{split}
         {\bf u}^{j+\frac12} &= {\bf u}^{j} + \sum_{j=1}^{M} {\bf R}_j^T \widetilde{\bm \Xi}_j\widetilde{\bf K}_j^{-1} \widetilde{\bf R}_j\big(\tilde{\bf b} -  {\bf K}{\bf u}^{j}\big),\\
         {\bf u}^{j+1} &= {\bf u}^{j+\frac12} + {\bf R}_H^T {\bf K}_H^{-1} {\bf R}_H\big(\tilde{\bf b} -  {\bf K}{\bf u}^{j+\frac12}\big).
    \end{split}
\end{equation}
\Cref{fig:RAS} illustrates one iteration of the two-level Schwarz algorithm, highlighting each computational step. The contribution of the particular solution is shown in panel~(b) and the coarse approximation in panel~(d). 
  In this example, using \( m_j = 30 \) eigenvectors per subdomain and an oversampling width of \( o^\ast = 3 \) results in an effective approximation space and the method achieves sufficient accuracy in the solution and its derivatives within just a few iterations. For a detailed analysis of the approximation properties of the MS-GFEM coarse space for 3D elasticity problems, we refer to~\cite{benezech2024scalable}.

\section{Extending to nonlinear behavior} \label{sec:nonlinear}

\subsection{Aerospace composite nonlinearities} \label{sec:composite_NL}

% The iterative MS-GFEM provides an accurate approximation of both the solution and its derivatives. This accuracy enables the reliable computation of stress- and strain-based criteria. 

The iterative MS-GFEM provides an accurate approximation for the solution of a linear system, which enables the reliable computation of stress- and strain-based criteria. We now extend this framework to FE systems arising from
nonlinear elasticity. Among the wide range of nonlinear elastic models available in the literature for composite materials, we focus on two types of nonlinearities particularly relevant to the behavior of laminated composite structures:  
\begin{enumerate}
    \item Large displacements, which are essential to capture structural phenomena such as buckling.
    \item Cohesive zone models, which are used to represent one of the most critical failure mechanisms in laminate composites, e.g., in the form of delamination.
\end{enumerate}
We have therefore implemented nonlinear geometry \cite{nguyen2016efficient, cho2017geometrically, felippa2005unified} and the cohesive zone model~\cite{camanho2003numerical, turon2006damage, harper2008cohesive} and combined them to our \gls{NLMS-GFEM} framework. The common feature of both models is that the global problem can be written as a nonlinear residual equation. At each Newton step, this residual is linearized, and the
resulting tangent problem is solved by the two-level MS-GFEM/RAS method of Section~2. In both models, the global tangent stiffness matrix $\bf {K_{T}}( \bf {u})$, which accounts for nonlinearities, is the Jacobian of the internal force vector:
\begin{equation}
  {\bf K_T}(\mathbf u)
  :=
  \frac{\partial \mathbf f_{\rm int}}{\partial \mathbf u}(\mathbf u)
  =
  \sum_E {\mathbf A}_E^{T}K_{\bf T}^{(E)}({\mathbf u}^{(E)}){\mathbf A}_E,
  \label{eq:tangent-assembly}
\end{equation}
where $\mathbf A_E$ denotes the Boolean assembly operator, ${K_{\bf T}^{(E)}}({\mathbf u}^{(E)})$ is the element tangent stiffness matrices, and ${\mathbf u}^{(E)}$ is the vector of element displacement degrees of freedom. Here we use the superscript $\bullet^{(E)}$ to differentiate element matrices and element vectors from their counterparts assembled on subdomains and in the coarse space. Before describing the algorithm, we define the element tangent stiffness matrices for the two nonlinear models.
% To account for non-linear behavior we compute the tangent stiffness matrices of the elements that depend on the displacement field and/or its derivative: the material \rob{strain $\epsilon$ and stress $\sigma$}. The tangent stiffness matrix, which accounts for nonlinearities, is denoted by $\bf {K_{T}}( \bf \tilde{u})$ is the
% Jacobian of the internal force vector,
% \begin{equation}
%   {\bf K_T}(\mathbf u)
%   :=
%   \frac{\partial \mathbf f_{\rm int}}{\partial \mathbf u}(\mathbf u)
%   =
%   \sum_E \mathbf A_E^{T}K_{\bf T}^E(\mathbf u^E)\mathbf A_E .
%   \label{eq:tangent-assembly}
% \end{equation}
%
% In the following, \rob{we consider element matrices and element vectors and differentiate them from their counterparts assembled on subdomains and in the coarse space via a superscript $\bullet^{(E)}$}.

\paragraph{Co-rotational framework for nonlinear geometry.}

In order to represent large nonlinear displacements, we employ the co-rotational framework~\cite{nguyen2016efficient}. 
The co-rotational idea is to split the motion of the element into a rigid-rotation part and a deformation part.
%The key idea is to divide the nonlinear element deformation into two parts.
Let $R_{\textit{E}}$ denote the rigid rotation of the element, computed element-wise from the current nodal position.
Let ${\bf x}_0$ and ${\bf X}_0$ denote the current and reference positions of the barycenter of the co-rotating element frame. 
The rotation-free displacement of node $a$ of an element with $N_E$ nodes is
\[
{\bf u}^{(E)}_{a} = R_{E}^{T} ({\bf x}_{a} - {\bf x}_{0}) - ({\bf X}_{a} - {\bf X}_{0}),\; a = 1, \dots N_E.
\]
% The corresponding local coordinate system is called the co-rotational frame.
%A rotational tensor $R_{\textit{c}}$ encodes the projection of the element frame into the co-rotational one. 
In the co-rotational frame, the local internal force is
\[
F_{int}^{(E)} = P_E^T K^{(E)} {\bf u}^{(E)},
\]
where $K^{(E)}$ denotes the linear elastic element stiffness matrix. The nonlinear projector $P_E$ that maps variations in global nodal displacements to variations of the rotation-free local displacement vector is defined as
\[
P_{E} = I - P_{E,S} P_{E,\theta},
\]
where $I$ is the identity matrix, $P_{E,S}$ denotes the lever-arm matrix and $P_{E,\theta}$ the nonlinear rotation projector, see~\cite{nguyen2016efficient} for an in-depth description.
The element tangent stiffness matrix is
\[
K_{\bf T}^{(E)}  = R_{E}^T \overline{K}_{\bf T}^{(E)} R_{E},
\]
%({\bf u^{(E)}})
where $\overline{K}_{\bf T}^{(E)}$ is the consistent tangent stiffness matrix in the co-rotational frame, it contains the material stiffness contribution and geometric terms arising from the variation of the element rotation.
In practice, the symmetric part of the local co-rotational tangent matrix ensure quadratic convergence~\cite{nguyen2016efficient}, it is computed as
\[
(\overline{K}_{\bf T}^{(E)})_{sym} = P_E^T K^{(E)} P_E - [\text{spin} (F_{int}^{(E)})] P_{E,\theta}^T - P_{E,\theta} [\text{spin} (F_{int}^{(E)})]^T P_E
\]
with the skew-symmetric matrix defined as
%\[
\begin{equation*}
[\operatorname{spin}(F^{(E)}_{\mathrm{int}})]
  = \big[\operatorname{spin}(F^{1}_{\mathrm{int}}), \dots, \operatorname{spin}(F^{N_E}_{\mathrm{int}})\big]^T,
\end{equation*}
where
\begin{equation*}
\operatorname{spin}(\mathbf{f}) =
\begin{bmatrix}
0 & -f_3 & f_2\\
f_3 & 0 & -f_1\\
-f_2 & f_1 & 0
\end{bmatrix}
\quad \forall\, \mathbf{f} \in \mathbb{R}^3.
\end{equation*}
%\]

\paragraph{Cohesive zone model.} We next formulate the cohesive-zone model (CZM) used to represent inter-ply delamination \cite{camanho2003numerical, turon2006damage}. Under normal tensile or out-of-plane through-thickness shear loading, the inter-ply may open, thus debonding laminate plies. The CZM models the onset of failure and the propagation of the delamination. In the following, the main features of the CZM are described. An extensive model description and analysis is given in Turon et al.~\cite{turon2006damage}.
The cohesive elements are three-dimensional hexahedron but with a very thin thickness and could only represent cracks normal to their thickness. 
Let $\Gamma_d^E$ be the material discontinuity, dividing the element into two parts $E^+$ and $E^-$. The displacement jump is defined as
\[
\llbracket {\bf u}^{(E)} \rrbracket = {\bf u}^+ - {\bf u}^-.
\]
Using the rigid rotation of the element $R_E$ the displacement jump in the local coordinate system is defined as
\[
\varDelta^{(E)} = R_E^T \llbracket {\bf u}^{(E)} \rrbracket,
\]
%Using \gls{FE} discretization, 
while the displacement jump $\varDelta^{(E)}$ is approximated from the nodal displacement ${\bf u}^{(E)}$ of a cohesive element as
\[\varDelta^{(E)} = R_E^T \bar{N_K} {\bf u}^{(E)} =  \bar{B} {\bf u}^{(E)}\],
where $\bar{N_K}$ are Lagrangian shape functions defined for the cohesive
elements~\cite{camanho2003numerical}.

A constitutive law relates element cohesives tractions 
${\bf \tau}^{(E)}$ to the displacement jumps $\varDelta^{(E)}$. The constitutive law of the cohesive element is formally written as follows
\begin{equation*}
% \tau^{(E)}_j  &= \tau(\varDelta^{(E)}_i) \\
% \dot\tau^{(E)}  &= D^{\textit{tan}}\, \dot\varDelta^{(E)}
% \\ \dot\tau^{(E)}_j    &= D^{\textit{tan}}_{ji}\, \dot\varDelta^{(E)}_i
\partial\tau^{(E)}_j = D^{\textit{tan}}_{ji}\, \partial\varDelta^{(E)}_i ,
\quad \text{where} \quad \tau^{(E)} = \tau(\varDelta^{(E)})
\end{equation*}
and $D^{\textit{tan}}$ is the constitutive tangent stiffness tensor~\cite{turon2006damage}. The evolution of $\tau(\varDelta^{(E)})$ used in this paper (as defined by Turon et al.) has a bilinear form. It has an initial penalty stiffness of $K_p$ when the crack is closed. When the displacement jump exceeds a threshold, the stiffness of the element decreases following the evolution of the damage variable
\[
d = \begin{cases}
      0 &\text{if} \quad \lambda < \varDelta^{0},\\
      \dfrac{\varDelta^{f} (\lambda - \varDelta^{0})}{\lambda (\varDelta^{f} - \varDelta^{0})} &\text{if} \quad  \varDelta^{0} < \lambda < \varDelta^{f}, \\
      1 &\text{otherwise},
\end{cases} 
\label{eq:damageCZ}
\]
where $\lambda = \|\varDelta\|_2$ and $\varDelta^{0}$ and $\varDelta^{f}$ are the displacement jump thresholds that switch the cohesive element between the three states: not damaged, damaging, and broken. Both depend on physical parameters: the material strength $[\tau^0_0, \tau^0_1, \tau^0_2]$, the fracture energies $[G_{Ic}, G_{IIc}, G_{IIIc}]$ and the Benzeggagh and Kenane factor $\eta$ \cite{benzeggagh1996measurement}. 
%A complete description of $\varDelta^{0}$ and $\varDelta^{f}$ is given in \cite{turon2006damage}. %eq.(45) and eq.(36), respectively.
Finally, the internal forces of the cohesive element are given as
\[F_{\textit{int}}^{(E)} = \int_{\Gamma_d} \tau^{(E)} \bar{B}  \quad \text{d} \Gamma^{(E)}_d\]
and an approximation of the tangent stiffness matrix is obtained with
\[K_T^{(E)} \approx \int_{\Gamma_d} \bar{B}^T D^{\textit{tan}} \bar{B}  \quad \text{d} \Gamma^{(E)}_d\].

%%% If you think it is necessary to define Dtan, it is as follow
% The evolution of $D^{\textit{tan}}_{ij}$ follows the bilinear law
% \[
% D^{\textit{tan}}_{ij} =
%         \begin{cases}
%       D_{ij} &\textit{if } \gamma < \lambda \; \text{or} \; \varDelta^f < \lambda\\
%       D_{ij} - K\left[1 + \delta_{3j} \dfrac{\langle - \varDelta_j \rangle}{\varDelta_j}\right]\left[1 + \delta_{3j} \dfrac{\langle - \varDelta_i \rangle}{\varDelta_i}\right] H \varDelta_i \varDelta_j &\textit{otherwise} 
% \end{cases}
% \]
% \[
% \text{with } D_{ij} = \delta_{ij} K_p \left[1 - d(1+\delta_{3j}) \dfrac{\langle - \varDelta_j \rangle}{\varDelta_j}\right],
% \]
% where $\delta_{i,j}$ is the Kronecker delta, $\langle \rangle$ are the MacAuley bracket, $K_p$ a penalty stiffness responsible for the initial element stiffness, and
% $d \in [0,1]$ is the damage evolution variable. The multiplicative factor of $d$ in this equation ensures that if the normal displacement jump is negative, i.e. the element is compressed, the initial penalty stiffness is attributed to $D^{\textit{tan}}$, therefore penalizing elements surrounding the cohesive zone when interpenetrating each other.

\subsection{Nonlinear iterative MS-GFEM algorithm} \label{sec:NSA}

To solve the nonlinear problem using MS-GFEM, we employ the  algorithm shown in \Cref{fig:architecture}. It can be summarized as follows. 
The load is applied incrementally.
At the beginning of each load step, the tangent matrix is assembled, the local MS-GFEM
eigenproblems are solved, and the coarse basis is constructed. 
%During the subsequent Newton iterations, the basis is kept fixed while the local and coarse tangent matrices are updated.
At the $m$th Newton iteration of load step $n$, the fine-scale tangent problem has the form
\begin{equation*}
  K_{T}(\mathbf u_n^m) \delta\mathbf u_n^m=\mathbf r_n^m.
  \label{eq:tangent-problem}
\end{equation*}
The nonlinear MS-GFEM strategy is to apply the linear MS-GFEM/RAS algorithm constructed in Section~2 to this tangent problem. For efficiency reasons, however, the multiscale spectral space (equivalently, the matrix $\mathbf{R_H}$ in \eqref{eq:local-global-matrices}-\eqref{eq:two-step-algorithms}) is computed only once, at the beginning of
each load step, and is then kept fixed during subsequent Newton iterations. The coarse tangent stiffness matrix $\mathbf{K_H}$ is semi-updated at each Newton iteration using the current tangent stiffness matrices without recomputing the basis vectors.

% No GEVP update
% To ensure algorithmic efficiency, we adopt an incomplete Newton scheme in which the coarse space is linearized once per load increment; that is, the generalized eigenvalue problem is solved only at the start of each increment and $\mathbf{R_H}$ is held fixed throughout the subsequent Newton iterations.

% The coarse tangent stiffness matrix $\mathbf{K_H}$ is semi-updated at each Newton iteration using the current local tangent stiffness matrices $K^{T}_{\Omega_{j}^*}$, without recomputing the basis vectors.

% Convergence criterion
We use an inexact Newton scheme to ensure convergence. Local residual functions
\[r_j = {F_{\Omega_j^*}}_{\textit{ext}} - {F_{\Omega_j^*}}_{\textit{int}}\]
are computed for each subdomain and the global residual is defined in the infinity norm over $\Omega$. The residual optimization is then performed for a given accuracy, corresponding to a fraction of the initial residual (${\bf r}_{0}$) at computed before the Newton iterations. 
%In the following, 
The targeted residual reduction of $\epsilon = 1.0 \times 10^{-5}$ has been chosen empirically. 

\begin{figure}[t]
    \centering
    \includegraphics[width=0.9\linewidth]{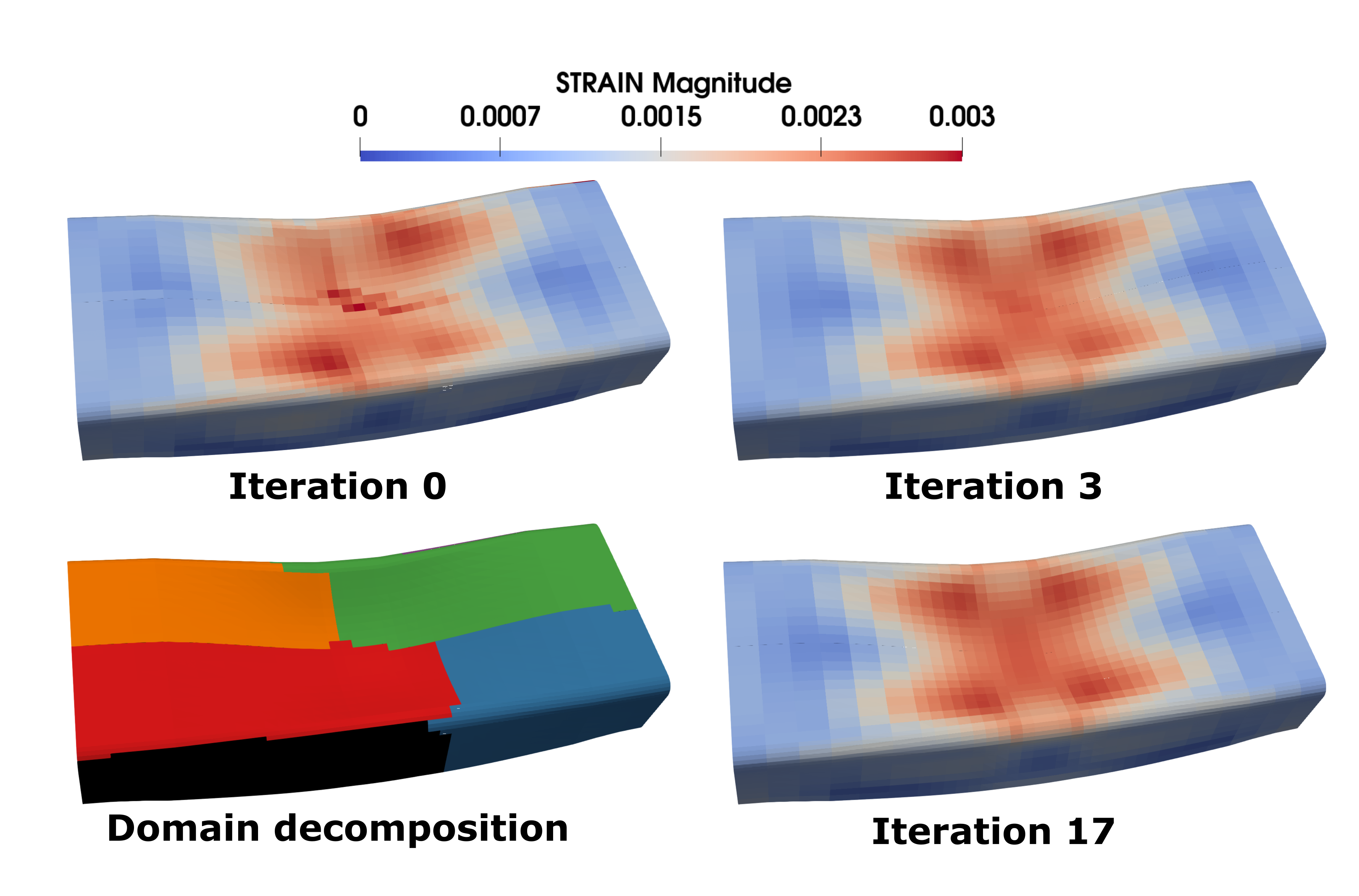}
    \caption{Iterative MS-GFEM analysis. The magnitude of the strain field is used to visualized the convergence. The iteration 0, 3 and 17 have been cherry-picked and visualized next to this example domain decomposition.}
    \label{fig:TLRAS}
\end{figure}

% TODO Solve TLRAS for fixed K with an image
At each Newton iteration, we optimize the residual in two steps. First, the iterative MS-GFEM is performed for fixed tangent stiffness matrices ${\mathbf{K}^{T}_{\Omega_{j}^*}}$ and ${\bf K_{H}}$ to optimize the approximation of the solution, especially at subdomain boundaries, before computing tangent stiffness matrices. \Cref{fig:TLRAS} illustrates the convergence of the iterative MS-GFEM procedure. At Iteration 0, we observe strong non-symmetries, as well as discontinuities of the strain field at subdomain boundaries. After 3 iterations, the field is symmetric, but some non-smoothness persists at subdomain boundaries. After 17 iterations we reach the convergence criteria with a smooth strain field over $\Omega$.

% Line search

The iterative MS-GFEM shows some oscillations around the solution, probably due to keeping the MS-GFEM basis fixed. Therefore, a one directional line search algorithm \cite{gould2003introduction} is used with line search factor $\alpha_{\texttt{search}} < 1$. In particular, $\alpha_{\texttt{search}}$ is initially set to $1$ and then decreased by a multiplicative factor of $0.7$.

% Change load increment
To ensure the convergence of the algorithm for challenging nonlinearities and to accelerate the procedure in the linear regime, we also use an adaptive load stepping strategy. If convergence is not reached or if several successive iterations converge, the load increment $\Delta F_{ext}$ is modified accordingly. 
The multiplicative factors used in the following to reduce/increase the load are $\alpha_{\texttt{red}} = 0.5$ and $\alpha_{\texttt{inc}} = 2$, respectively. 
% Not recomputing VH when load increment decreases  
Since the approximation space ${\bf R_H}$ is constructed at the beginning of a load increment, it is not updated after a reduction of load increment. Thus, the framework has no efficiency loss when $\Delta F_{ext}$ decreases.

\section{Implementation within \texttt{dune-composites}}

\begin{figure}[t]
  \centering
  \includegraphics[scale=0.8]{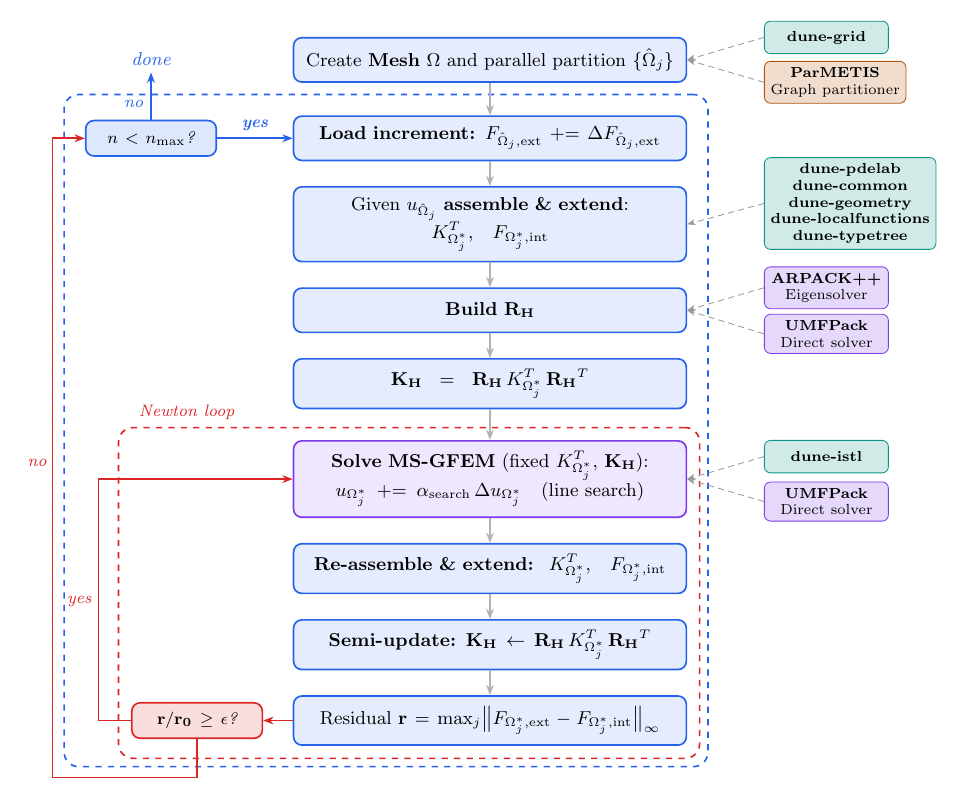}
  \caption{Software architecture of \gls{NLMS-GFEM} within \texttt{dune-composites}: Teal: \gls{DUNE} framework modules in teal;  external libraries in purple and amber.}
  \label{fig:architecture}
\end{figure}

For \gls{NLMS-GFEM}, we build on a number of software components we previously implemented in \gls{DUNE} \cite{DUNE} for the linear case. We only give a brief summary to focus on the nonlinear aspects, and refer to \cite{benezech2024scalable} for details.
\Cref{fig:architecture} gives an overview of the full software stack.

The \texttt{dune-composites} module~\cite{reinarz2018dune} depends on \texttt{dune-pdelab}~\cite{PDELAB} for \gls{FE} discretisations,
\texttt{dune-istl}~\cite{blatt2006iterative} for distributed sparse linear algebra, and the foundational modules \texttt{dune-grid},
\texttt{dune-geometry}, \texttt{dune-localfunctions}, and \texttt{dune-common}. External dependencies are Arpack$++$ \cite{lehoucq1998arpack} for local \glspl{GEVP}, UMFPack~\cite{UMFPACK} for sparse direct solves, and ParMETIS \cite{karypis1998multilevelk} for domain partitioning.

% Anne: I thought a flowchart might make the dependencies clearer, but in retrospect I'm not sure we need this and the algorithm listing. 

To represent intricate shapes of aerospace components, in \cite{reinarz2018dune} we used 
transformations of the fully structured, hyperrectangular \texttt{YASPGrid}
via the use of \texttt{GeometryGrid}, which enables smooth transformations of the underlying grid. This work-around was used because \texttt{YASPGrid} is the only grid implementation currently available in \gls{DUNE} that fully supports overlaps between subdomains.
%The only grid implementation currently available in \gls{DUNE} that fully supports overlaps between subdomains is \texttt{YASPGrid}. This is a fully structured hyperrectangle grid, and by itself clearly not suited to model the intricate shapes of aerospace components. In \cite{reinarz2018dune}, we worked around that limitation by wrapping \texttt{YASPGrid} in a \texttt{GeometryGrid}, which enables smooth transformations of the underlying grid. 
However, in aerospace engineering, there are domain shapes that cannot be represented by smooth transformations of hyperrectangles. We therefore moved to an unstructured grid with support for arbitrary domains, and use a graph partitioner in order to define subdomains. We adopt an unstructured mesh and decouple overlap
construction entirely from the grid layer: \gls{FE} matrices are assembled on non-overlapping subdomains and overlapping patches
$\Omega_j^*$ are built algebraically by propagating sparsity-pattern entries across subdomain boundaries using \texttt{dune-istl} data
structures, placing no constraints on element type or mesh topology. There are some intricacies to this approach; for details see \cite[Section 4.1]{benezech2024scalable}.

Domain partitioning is performed by ParMETIS ~\cite{karypis1998multilevelk}. Because overlap is constructed algebraically from the sparsity pattern, the size of each patch $\Omega_j^*$ and therefore the cost of all local solves is directly controlled by the surface area $|\partial\hat\Omega_j|$. Edge weights on the partition graph can therefore be used to preferentially cut along directions that minimise $|\partial\hat\Omega_j|$. In the large-scale application of \Cref{sec:numres}, cuts in the through-thickness direction are penalised to favour in-plane subdomain boundaries, reducing patch sizes and local problem dimensions.

The eigenproblems in \gls{MS-GFEM} are formulated in the A-harmonic subspace. Since we operate on regular \gls{FE} spaces in the implementation, we follow \cite{ma2021error}
%\Cref{localEVP} 
and embed the A-harmonicity condition directly in the eigenproblems. We refer to \cite[Section 4.3]{benezech2024scalable} for details. Finally, we have to augment the local bases with particular solutions in order to represent body forces and nonzero Dirichlet \gls{BC} \cite[Section 4.4]{benezech2024scalable}.

%Anne: not sure this part is needed
Each MPI rank owns one or more complete subdomains, with the count per rank tuned so that the local \gls{GEVP} and \gls{FE}
matrices fit within available per-core memory. The parallel structure of \Cref{fig:architecture} is highly
favourable for distributed-memory execution. Every operation on subdomain-local data, assembly of $K^T_{\hat\Omega_j}$, overlap
extension to $K^T_{\Omega_j^*}$, construction of $\mathbf{R_H}$, and all re-assembly steps within the Newton loop, is embarrassingly
parallel across ranks with no inter-process communication.

The entire nonlinear algorithm requires only three global synchronisations per Newton step:
\begin{enumerate}
  \item the coarse assembly $\mathbf{K_H} = \mathbf{R_H}\,K^T_{\Omega_j^*}\,\mathbf{R_H}^T$, and
  \item the global residual check $\mathbf{r} = \max_j \|r_j\|_\infty$.
  \item The semi-update $\mathbf{K_H} \leftarrow \mathbf{R_H}\, K^T_{\Omega_j^*}\,\mathbf{R_H}^T$ at each subsequent Newton step.
\end{enumerate}

%Anne: maybe move to rsults section, trying to argue that this is the correct implementation
Communication volume at all three points scales with the coarse dimension $n_H = \sum_j n_j^{\mathrm{ms}}$ rather than with the
fine-scale DOF count $n_h$. In the application of \Cref{sec:numres}, $n_H \approx 9{,}600$ against $n_h \approx 2.1 \times 10^6$,  so the collective operations are negligible relative to the local computation at any realistic core count.

The $A$-harmonic condition is embedded in the \glspl{GEVP}, yielding problems solved independently on each subdomain by the owning rank with no inter-rank communication.
Each problem is handled in-process by Arpack~\cite{lehoucq1998arpack} via the Arpack$++$ C++ wrapper in symmetric shift-invert mode.
The shift-invert transformation requires repeated application of $(A-\sigma B)^{-1}$, factorised once with UMFPack~\cite{UMFPACK} and
reused across all Arnoldi iterations.
The coarse solve is not the bottleneck, timing data in
\Cref{sec:numres} shows that the Newton optimisation time per increment is consistently shorter than the coarse-space update time.

\section{Numerical Results}\label{sec:numres}

Verifying its correctness, we first apply our method to established benchmark problems. Their low computational cost allows us to compare our solutions against simple direct solves. Then, we proceed to test against experimental data from a real-world aerospace structure. Finally, we investigate the method's coarse space properties and parallel scalability.

We perform the numerical experiments on the Hamilton HPC Service at Durham University. Its latest version, called \emph{Hamilton8}, provides a total of 15,616 CPU cores, 36TB RAM and 1.9PB disk space. \emph{Hamilton8} is composed of 120 standard compute nodes, each with 128 CPU cores (2x AMD EPYC 7702), 256GB RAM and 400GB local SSD storage. 

All coarse spaces are constructed with a maximum of 30 eigenvectors per subdomain and an oversampling size of 3. The reader is referred to \cite{benezech2024scalable} for a complete analysis of these model parameters in the coarse approximation.

\subsection{Nonlinear geometry}

\begin{figure}
    \centering
    \includegraphics[width=\linewidth]{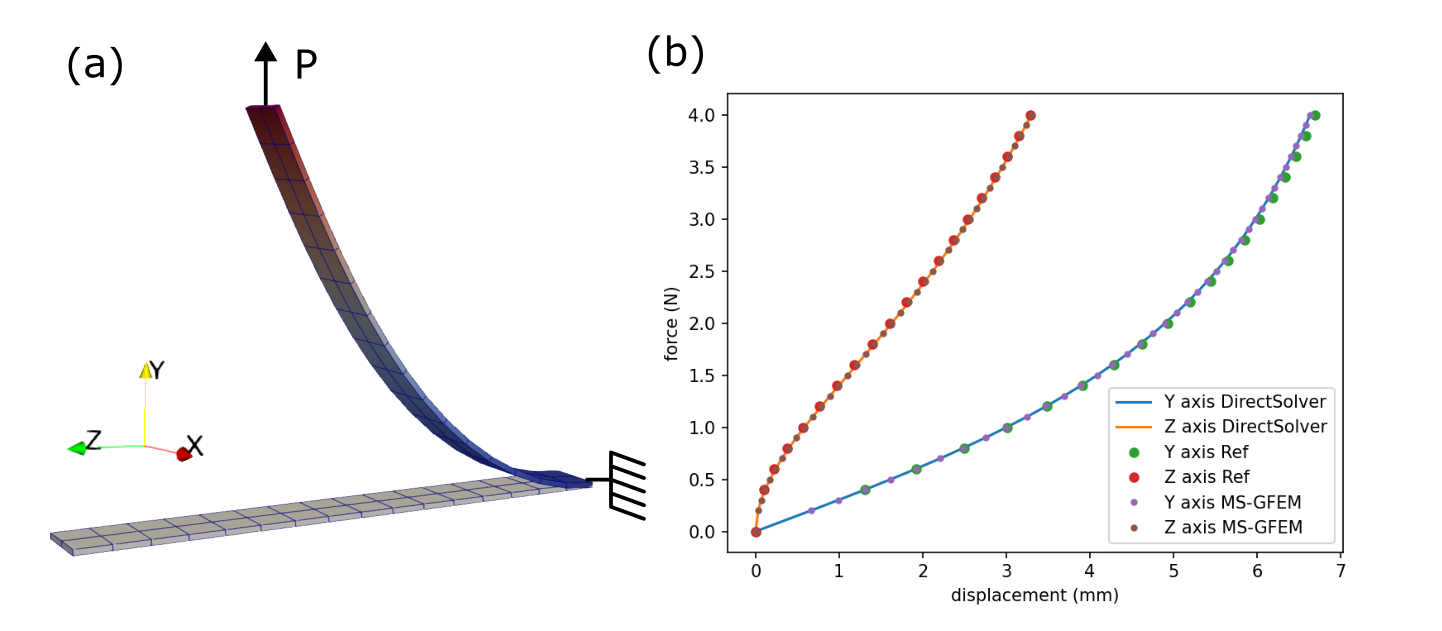}
    \caption{Nonlinear geometry benchmark test: cantilever beam subjected to a end shear force. The support, the \gls{BC}s and the deformed state are shown in (a) while the output force / absolute displacement curve of the load application node is plotted for two directions: $Y$ and $Z$ in (b). Three set of curves are overlayed, the reference data from~\cite{sze2004popular} (Ref), the result with a direct full-scale solver in-built in \gls{DUNE} (DirectSolver) and the result from our approach (MS-GFEM).}
    \label{fig:nlgeom}
\end{figure}

To validate our approach with respect to large displacement, we use the model of a cantilever beam subjected to end shear force~\cite{sze2004popular}. The beam is modeled with an isotropic behavior, with an elastic modulus of $E=1.2 \times 10^{6}$.
It has dimensions $10.0 \times 1.0 \times 0.1 \, \text{mm}^3$  and the corresponding model is discretized with $16 \times 2 \times 1$ elements. A clamped \gls{BC} (Dirichlet) is applied at one end, while a vertical force $P=4N$ (Neumann) is imposed at the other end, as illustrated in~\Cref{fig:nlgeom}(a). Since linear 8-DoF elements are insufficient to reproduce such a displacement with the given discretization, we choose quadratic 20-DoF elements. Our method replicates the benchmark result; see \Cref{fig:nlgeom}(b). 

This test also demonstrates the generality of our method regarding fine-scale model choices: The method readily handles a serendipity element discretization without any adaptation. In the following examples, we return to linear elements since that mesh discretization is sufficient there.

\subsection{Cohesive zone model}

\begin{figure}
    \centering
    \includegraphics[width=\linewidth]{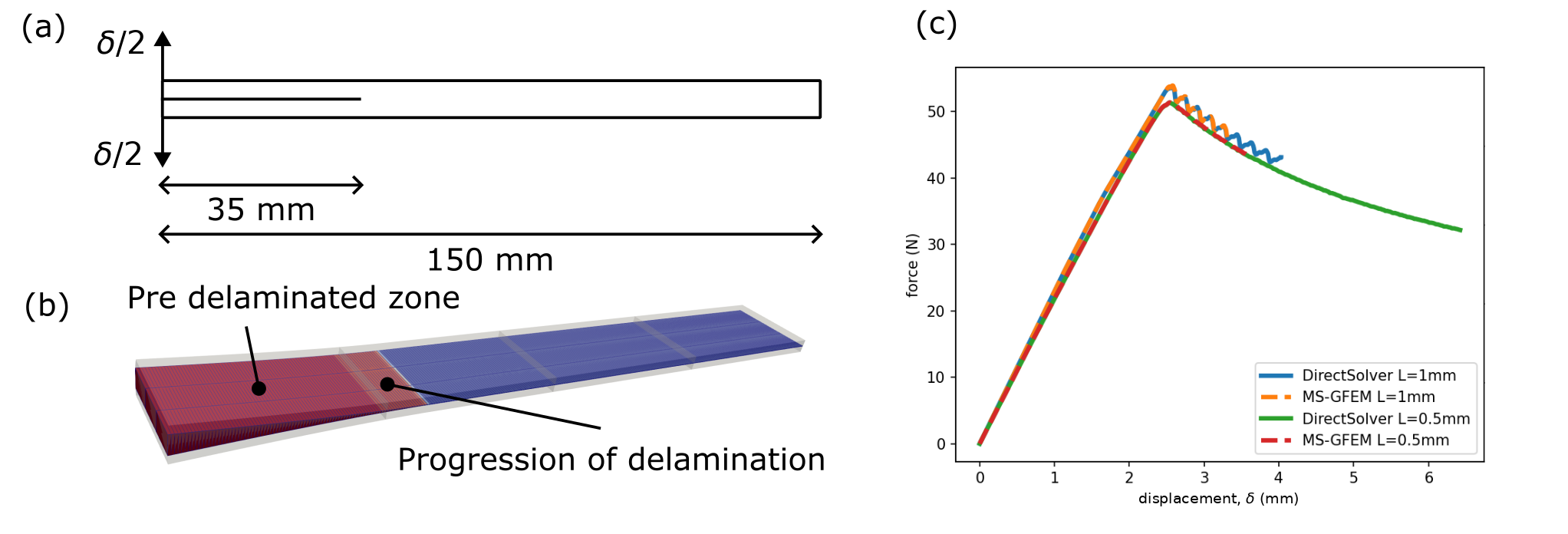}
    \caption{Double cantilever beam (DCB) benchmark. (a) shows the the model geometry, while (b-c) show the simulation result. (b) presents the deformed mesh at the last step of the simulation, highlighting the cohesive layer in between of transparent top and bottom plies. The non-overlapping decomposition is also highlighted with subdomain interior boundaries (4 subdomains). (c) shows the reaction force vs. displacement imposed curve for both meshes, comparing against a direct solver reference.}
    \label{fig:dcb}
\end{figure}

For the cohesive zone model, we study two benchmark cases from~\cite{harper2008cohesive}. In~\Cref{fig:dcb}, we first depict the double cantilever beam (DCB) test and demonstrate the capabilities of our approach for the most commonly used case: modeling the initiation and propagation of the opening fracture mode (Mode~I). For the cohesive element, it corresponds to a pure axial loading in the direction of the normal to the cohesive surface $\Gamma_d$. The simulation parameters are taken from Harper et al.~\cite{harper2008cohesive}. A beam of $150.0\times 20.0\times 3.1 \, \text{mm}^3$ is composed of a cohesive layer ($0.1$\,mm thick) sandwiched between two unidirectional (UD) composite plates. The UD material has an orthotropic behavior with an anisotropic (fiber) direction following the length of the beam: all material parameters (elastic composite parameters and cohesive properties) are detailed in~\cite{harper2008cohesive}.
Two mesh discretizations have been tested, one giving a cohesive element length of $0.5$\,mm and the other twice larger, with $150 \times 2 \times 3$ and $300 \times 2 \times 3$
%[$150/300 \times 2 \times 1_{\texttt{per layer}}$] 
elements, respectively. The beam is pulled at one end on both the upper and lower edges with an imposed (Dirichlet) displacement of $\delta_{max}/2 = 4$\,mm apart; see~\Cref{fig:dcb}(a). A precrack, corresponding to a damaged area in which the cohesive elements initially have zero stiffness, is introduced over $35$\,mm of beam length.

The Nonlinear MS-GFEM exactly reproduces the fine-scale solution obtained from a direct solver reference. Both onset and  propagation of damage are captured by the multi-scale method. Importantly, we observe propagation of damage across subdomain boundaries. No \textit{a-priori} measure is needed to facilitate that, since our approach does not assume scale separation, again highlighting its generality. Furthermore, the effect of mesh size, typical for the implementation of this cohesive behavior~\cite{turon2007engineering}, is also captured by our multi-scale approach. 

\begin{figure}
    \centering
    \includegraphics[width=\linewidth]{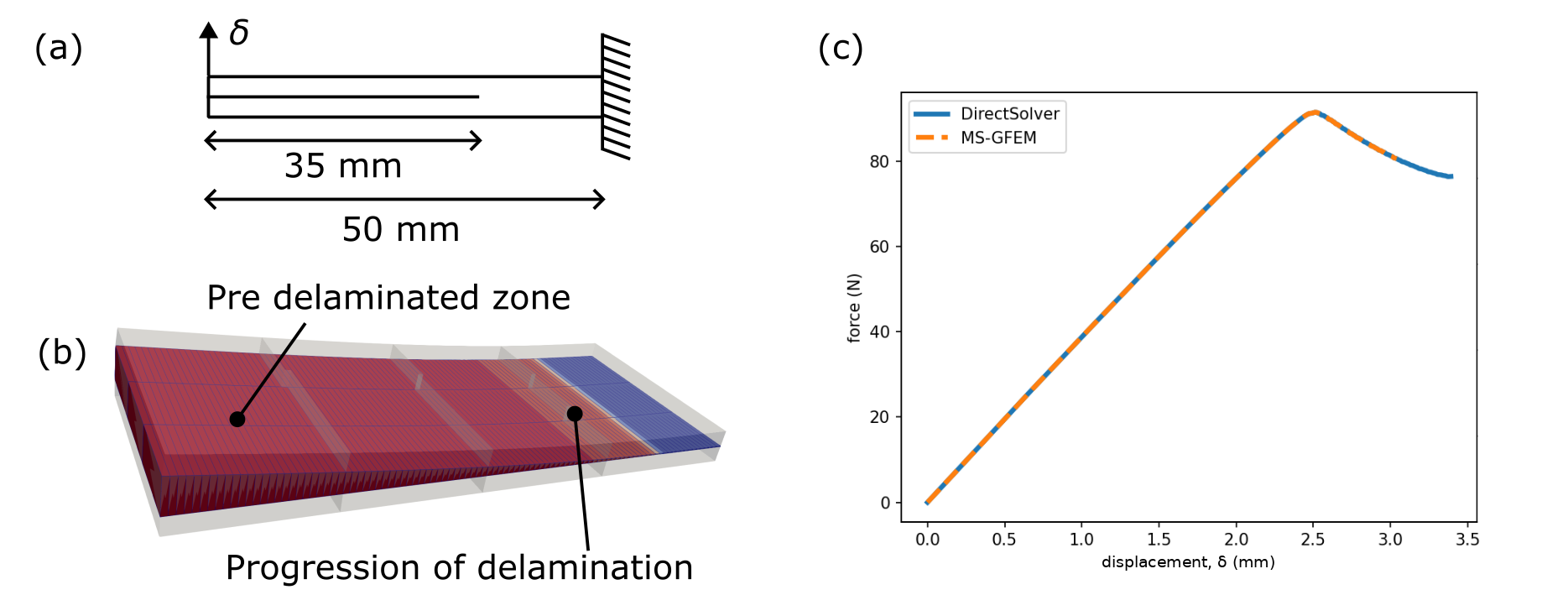}
    \caption{Fixed-ratio mode-mixity (FRMM) benchmark. The model geometry is shown in (a), while (b-c) show simulation results. In (b), the deformed mesh at the last step of the simulation is shown, highlighting the cohesive layer in between the top and bottom plies (transparent). The non-overlapping decomposition into 4 subdomains is highlighted by showing interior boundaries. In (c), we show reaction force vs. imposed displacement for our method and a direct solver.}
    \label{fig:frmm}
\end{figure}

To fully analyze our implementation of the cohesive zone and the nonlinear MS-GFEM response, we employ a second benchmark that introduces mode-mixity loading on the cohesive element, i.e., the Fixed-Ratio Mode-Mixity (FRMM) case from~\cite{harper2008cohesive} illustrated in~\Cref{fig:frmm}. Non-symmetric loading introduces a out-of-plane shear mode (mode II) in addition to the opening mode (mode I). The simulation setup is similar to the DCB test, with a shorter beam ($50$ mm) and non-symmetric loading: on one end the surface is clamped, and on the pre-cracked end the top edge is pulled by $\delta_{max} = 5$ mm (Dirichlet). 

Once more, our approach reproduces fine-scale behavior. We make the same observations as for the DCB test: independence of the subdomain cut, and ability to capture both onset and progression of damage.

\subsection{Application to an aerospace structure}

\begin{figure}[t]
    \centering
    \includegraphics[width=0.9\linewidth]{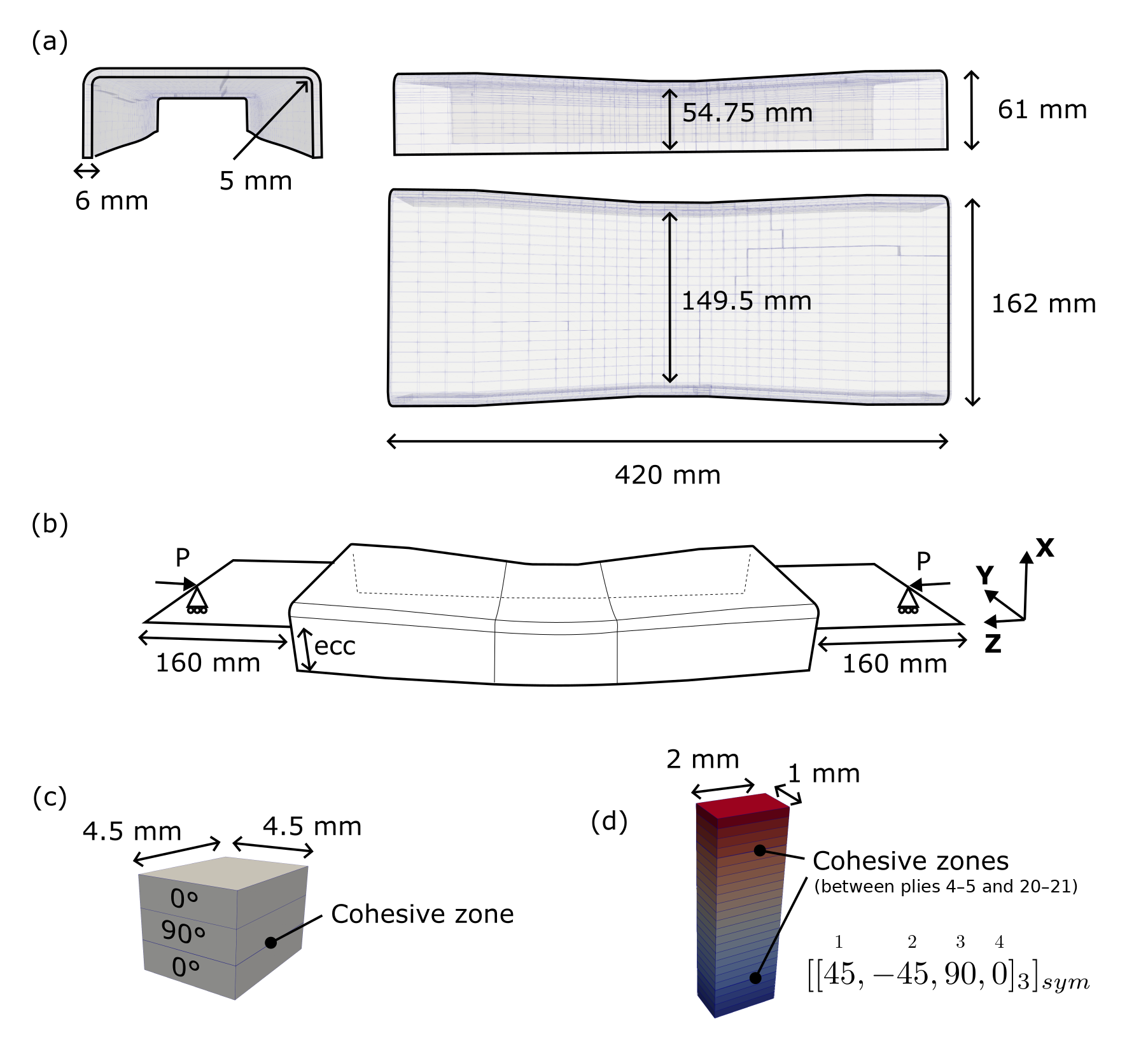}
    \caption{Model description of the C-spar test cases. The global geometry is described in (a), the \gls{BC} are schematized in (b) and the two [through thickness discretizations / stacking sequence / element sizes] studied in this paper are visible respectively in (c) and (d).}
    \label{fig:model_geom}
\end{figure}

Here, we apply our approach to a real aerospace composite structure, a C-section-shaped spar (C-spar) with a restricted middle section (\Cref{fig:model_geom}). Full details of the specimen and test set-up are given in \cite{Scarth1}. To compare to the fine-scale solution we start with a rather coarse model in \Cref{sec:cspartestcase}. In addition, a study of the evolution of the eigenbasis across nonlinear iterations is performed. In \Cref{sec:csparrealcase}, we finally show the scalability of our method on an HPC system and compare with actual experimental data.

\Cref{fig:model_geom} describes the geometry of the C-spar and the applied \gls{BC}. The C-spar has been loaded in compression, but the line of application of the load is free to rotate around the Y-axis, corresponding to simply supported \gls{BC}; see \Cref{fig:model_geom}(b). Experimentally, several positions of the load application (``ecc'' in \Cref{fig:model_geom}(b)) have been tested. The objective is to activate different buckling modes of the structure. The line of application of the load is also shifted from the end surface by $160$\,mm (\Cref{fig:model_geom}(b)). Experimentally, a steel-made rig structure is clamped to the sample and connected with a joint to the testing machine. 
% The usual way of applying simply supported and deported \gls{BC}, adding an extra global DoF tied to the surface DoFs, is complex to implement with our approach: the global DoF would have to be included in several subdomains' assembly, complicating the handling of partition of unity, overlap, and oversampling. 
To represent this problem-specific boundary condition we add an additional layer of elements at both ends of the model (\Cref{fig:HPC}(a)). These extra elements have an elastic isotropic behavior with elastic properties ($E_{rig}$, $ecc$) that must be calibrated with experimental results.

\begin{table}[t]
\caption{Model properties}
\label{tab:prop}
\begin{center}
\scalebox{0.7}{
\begin{tabular}{ r l r r l r l }
&\multicolumn{2}{c}{Composite elastic properties} & \multicolumn{2}{c}{Cohesive properties} & \multicolumn{2}{c}{Boundary condition} \\
\hline
\multicolumn{2}{c}{} & & HPC case (\ref{sec:csparrealcase}) & Coarse case (\ref{sec:EVupdate}) & \multicolumn{2}{c}{}\\
\hline\hline
$E_{11}$ & $150\times10^3$ MPa  & $\tau^0_2$ (out of plane) & $20.9$ MPa & $13.9$ MPa & $E_{rig}$ & $2\times10^6$ MPa \\ 
$E_{22}=E_{33}$ & $11380$ MPa   & $\tau^0_0 = \tau^0_1$ (in plane) & $41.0$ MPa & $27.3$ MPa & $ecc$ & $47$ mm \\ 
$G_{12}=G_{13}$ & $5170$ MPa    & $G_{Ic}$  & $0.26$ N/mm &=& \multirow{3}{6em}{ }& \\
$G_{23}$ & $3980$ MPa           & $G_{IIc} = G_{IIIc}$ & $1.002$ N/mm &=&& \\
$\nu_{12}=\nu_{13}$ & $0.32$    & $K_p$  & $10^6$ MPa &=&& \\
$\nu_{23}$ & $0.436$            & $BK$  & $1.45$  &=&& \\ 
\hline
\end{tabular}
}
\end{center}
\end{table}

As this paper will focus on the application of the method, we study only one set of boundary parameters. Uncertainty quantification and calibration studies have also been conducted are reported in Scarth et al.~\cite{Scarth1}. \Cref{tab:prop} summarizes the properties used for the C-spar examples. 
Ideally, the machine/rig is stiffer than the tested specimen, making sure the recorded deformation is exclusive to the specimen. In reality, the experimental setup is subjected to compliance, i.e. parasitic displacement from the testing machine / rigs. Despite the compliance of the system, we assume a perfect \gls{BC} to simplify the problem with a rig modulus $E_{rig}$ nonphysically high.
In addition, the cohesive strengths $\tau^0_i$ are adapted to the mesh size of the two problems considered following the work by Turon et al.~\cite{turon2007engineering}. 

\subsubsection{Buckling \& delamination problem}\label{sec:cspartestcase} \label{sec:EVupdate}

%In this section, a realistic part is studied with a coarse discretization. Contrary to the benchmark test problems, we apply our method to the C-spar defined above (\cref{fig:model_geom}). In particular, we will compare our approach with a direct solve and further analyze the evolution of the coarse basis accounting for nonlinearities.

\begin{figure}
    \centering
    \includegraphics[width=\linewidth]{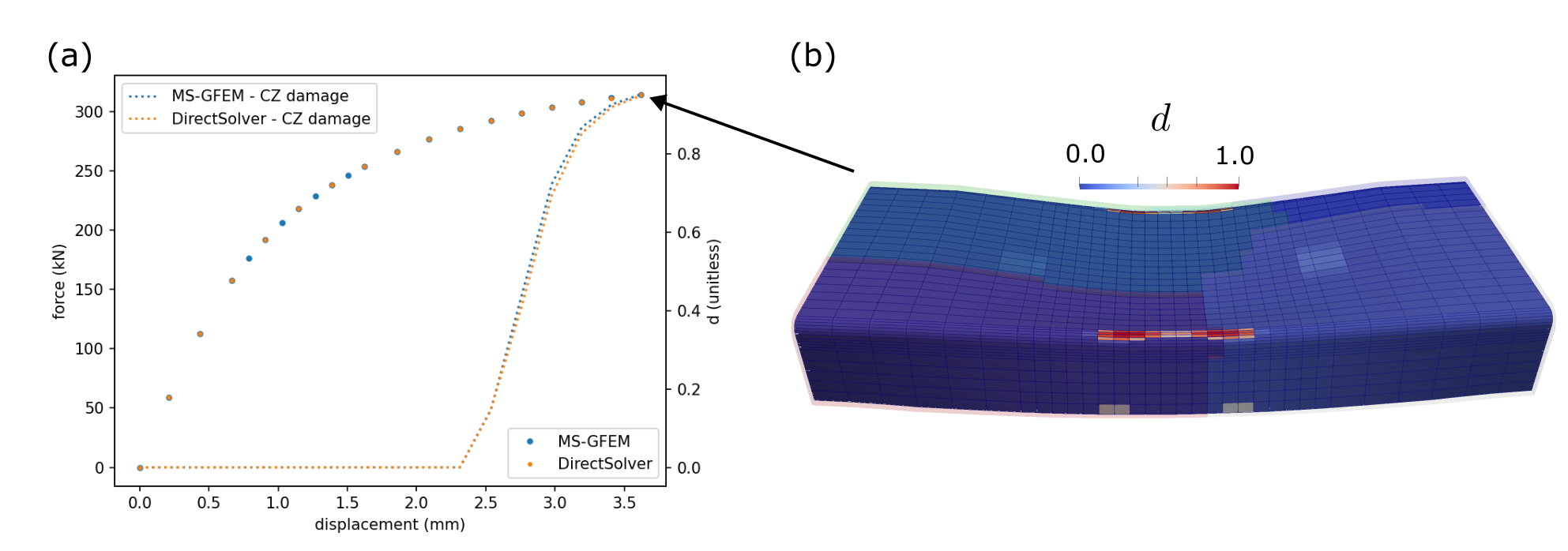}
    \caption{Simulation results of the C-spar compression test case. The load/displacement curve and the evolution of the maximum over the full domain of the cohesive damage variable $d$ (\cref{eq:damageCZ}) are plotted in (a) for both our approach and a direct solve. (b) shows the damage variable $d$ over the cohesive interlayer at the final nonlinear iteration. 
    }
    \label{fig:cspartest}
\end{figure}

The discretization of $\mathcal T_h$ is chosen relatively coarse here. The characteristic element size is $4.5$ mm and the stacking sequence has been reduced to three layers and one cohesive interlayer, as described in~\Cref{fig:model_geom}(c). The corresponding model has $27,300$ DoF, allowing a reasonable computational cost for the fine-scale solution used as a reference. The comparison between NL-MS-GFEM and a fine-scale solution can be seen in~\Cref{fig:cspartest}. As in the previous sections, we observe in~\Cref{fig:cspartest}(a) a good match for both the load/displacement curve and for the cohesive damage curve. The location of the onset of cohesive damage for the last nonlinear iteration is shown in~\Cref{fig:cspartest}(b). The composite layers are overlaid with low opacity, showing four subdomains. Note that damage onset is independent of the actual domain decomposition. Local maxima of $d$ are located in the corner and at the free edges.
The loading increment has been reduced by the solver at $\delta=0.6$ for NLMS-GFEM. This curve transition corresponds to the buckling of the structure, where geometric nonlinearities occur. Therefore, the coarse space has been updated more frequently for the global problem to converge. However, the load increment increases again after $1.6$\,mm applied, adapting the convergence scheme to accelerate the solve. The evolution of the coarse space is analysed in more detail in the following paragraph.

\begin{figure}[t]
    \centering
    \includegraphics[width=0.7\linewidth]{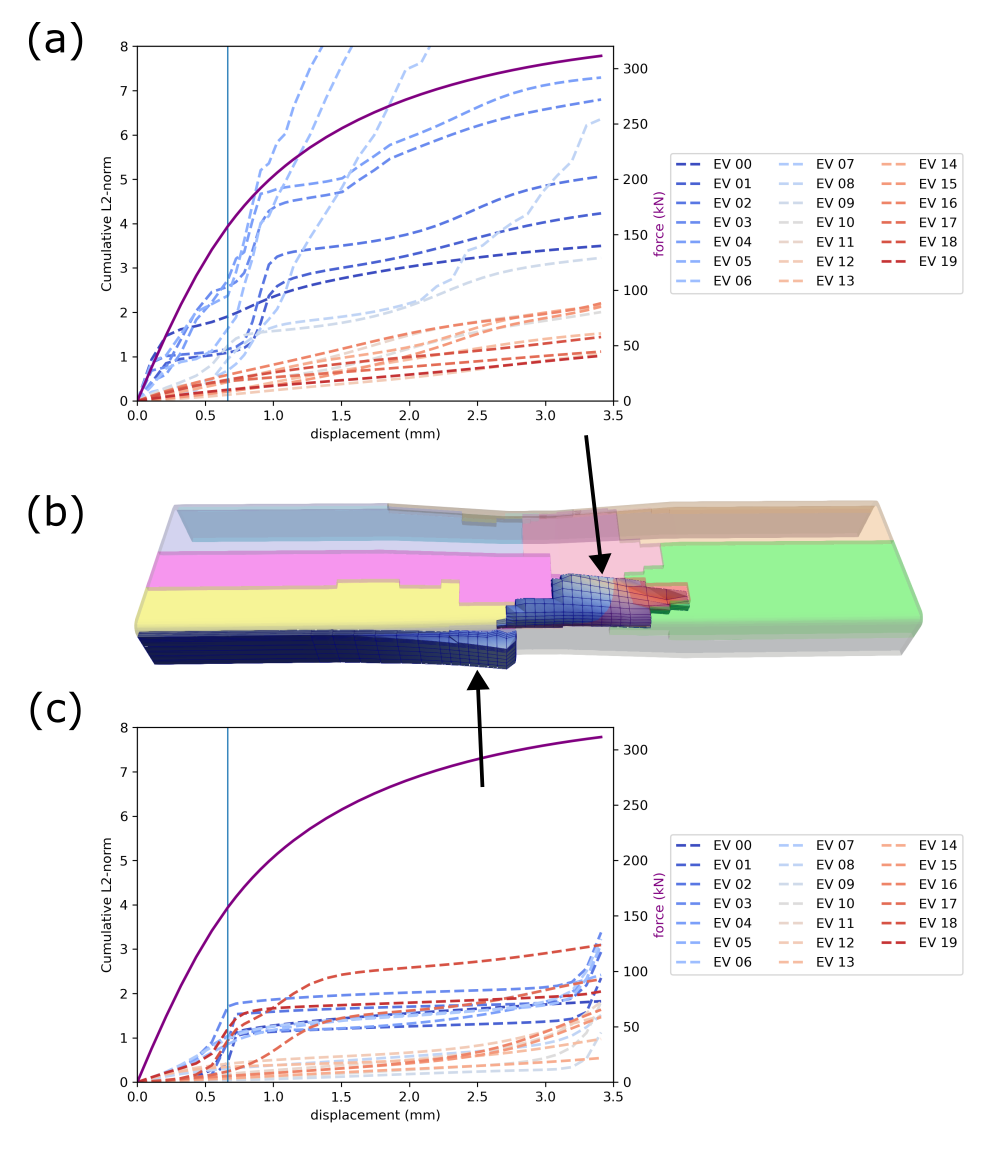}
    \caption{Evolution of the coarse space along the loading. The variation of the cumulative L2-norm of the difference between successive eigenvectors (EV) is plotted in dashed curves for the first 20 EV on two respresentative subdomains in (a) and (c); see (b) for their location in~$\Omega$. The chosen colours range from blue for eigenvectors corresponding to smaller eigenvalues to red for those with larger eigenvalues. To relate this to global nonlinear effects, the load/displacement curve is shown in purple in both graphs. For a clearer comparison between (a) and (c) the y-axes are fixed, leading to some variations exceeding the maximum of 8; the maximal value in (a) is reached for 'EV 07' with $\approx 14$. }
    \label{fig:EVbasisEvo}
\end{figure}

The evolution of the coarse space is studied in~\Cref{fig:EVbasisEvo}. The cumulative L2-norm ($\texttt{CL2-n}$) of the difference between successive eigen-vectors is define as
\[
\texttt{CL2-n}^{j,k} = \sum_{p=1}^{t} \| {\varphi_h^{j,k}}^{(p)} - {\varphi_h^{j,k}}^{(p-1)} \| \quad \forall j \in [0, N[, \quad k \in [0, m_j[
\]
where $t$ is the current increment of load. This simulation has been produced with more subdomains, but %In~\Cref{fig:EVbasisEvo} 
two representative subdomains are selected for the analysis. One is located at the center where most nonlinearities occur (a) and one is located on the side and therefore less subjected to nonlinearities (c). Several observations can be made from this study. 

\begin{enumerate}
    \item The adaptation of the load step follows the evolution of the coarse space. A significant reduction of the load step is observed at $\text{disp}=0.6$\,mm. It goes hand-in-hand with a significant change in all basis vectors. For subdomains such as (c), most eigenvectors change in this load step due to the structural buckling. In contrast, the central subdomain (a) is affected by a large deformation prior to global buckling. Here, lower-energy modes change during the first load increments. 
Our approach is effectively adapted to converge the structure buckling: the load step remains large (below $d=0.6$mm) when few subdomains need updates and reduces when nonlinearities are global.

 \item In each iteration, only part of the basis changes. Although visible in every subdomain, it is more pronounced for subdomains in the center, i.e., lower-energy modes are frequently updated with dramatic changes in (a), while the evolution of higher-energy modes is moderate. For subdomains such as (c), both low- and high-energy modes are affected. The eigenvectors $\# 18 -19$ are affected the most. Therefore, subdomain basis updates are adaptive and depend on the local subdomain deformation.

 \item Subdomain bases may remain constant for several iterations. After buckling (c) shows little evolution (between $\delta=1.0$\,mm and 3.0\,mm), which is in contrast to (a). The subdomain (c) bases remain stable for a while until the last few iterations, where cohesive damage occurs. To improve the efficiency of the global algorithm, the subdomain basis updates should be localized, depending on the local nonlinearities.
\end{enumerate}

\subsubsection{Scalability \& efficiency: a large scale problem}\label{sec:csparrealcase}

In this section, the performance of our approach is evaluated on a better resolved problem with more DoF. The domain is scaled to a real part that has been tested experimentally, thus allowing for a direct comparison of our approach with the experimental results. 

\begin{figure}
    \centering
    \includegraphics[width=\linewidth]{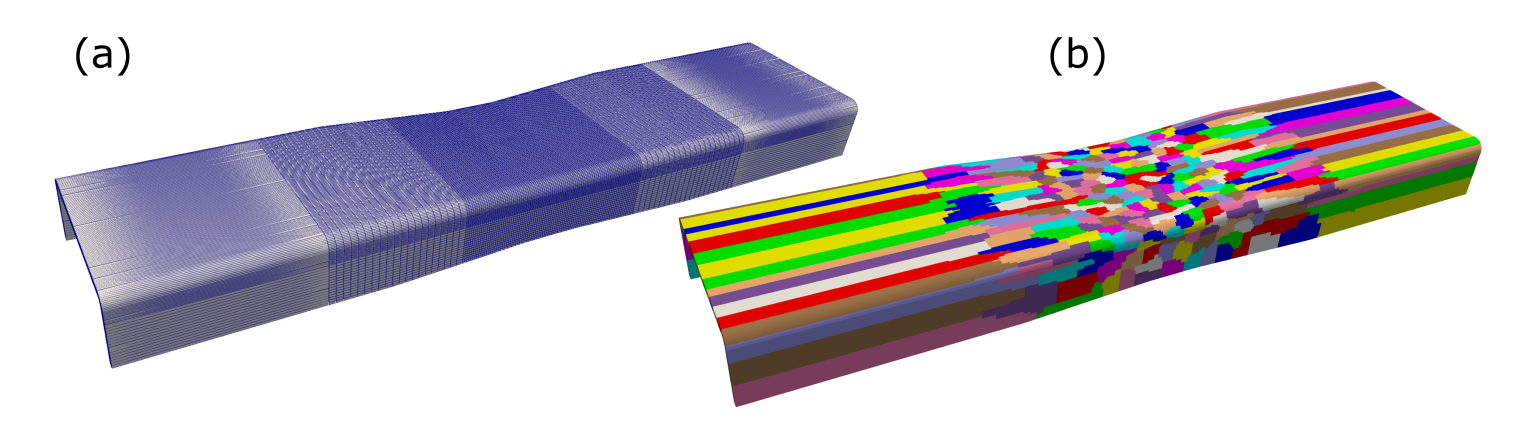}
    \caption{Full scale model of the Cspar tested experimentally. The discretization of $\mathcal T_h$ is visble in (a) and the domain decomposition into $320$ subdomains is presented in (b).}
    \label{fig:HPC}
\end{figure}

The discretized domain $\mathcal T_h$ is visible in~\Cref{fig:HPC}(a). A localized refinement has been performed in the central section to more accurately capture the nonlinearities that are predominant in this region. The number of through thickness elements and the characteristic length of the element are shown in~\Cref{fig:model_geom}(d). The model is a 24-layer laminated composite with two cohesive interlayers, located between layers 4-5 and 20-21. The anisotropic orientation of the local material follows the stacking sequence shown in~\Cref{fig:model_geom}(d). We choose to place cohesive elements next to the $0^{\circ}$ layers located at the top and bottom of the sequence, where failure is more likely to occur. The corresponding FE model has $2,089,962$ DoF.

The domain is decomposed automatically into 320 subdomains, as illustrated in~\Cref{fig:HPC}(b), using ParMETIS \cite{karypis1998multilevelk}. We only use a weight on the vertical edges (through thickness direction), thus favoring subdomain cuts in the plane directions. This reduces the surface area of $\partial \Omega_{j}$. Since overlap is created virtually~\cite{benezech2024scalable}, limiting $\partial \Omega_{j}$ also reduces the size of $\Omega_{j}^{*}$, thus optimizing the sizes and shapes of the final subdomains. The mean number of fine DoF per subdomain is $7342$. The coarse space has $\approx 9{,}600$ DoF, $30$ per subdomain, which reduces the size of the problem by a factor of $217$.%\todo{I don't understand those numbers. What are you referring to?}

\begin{figure}[t]
    \centering
    \includegraphics[width=0.57\linewidth]{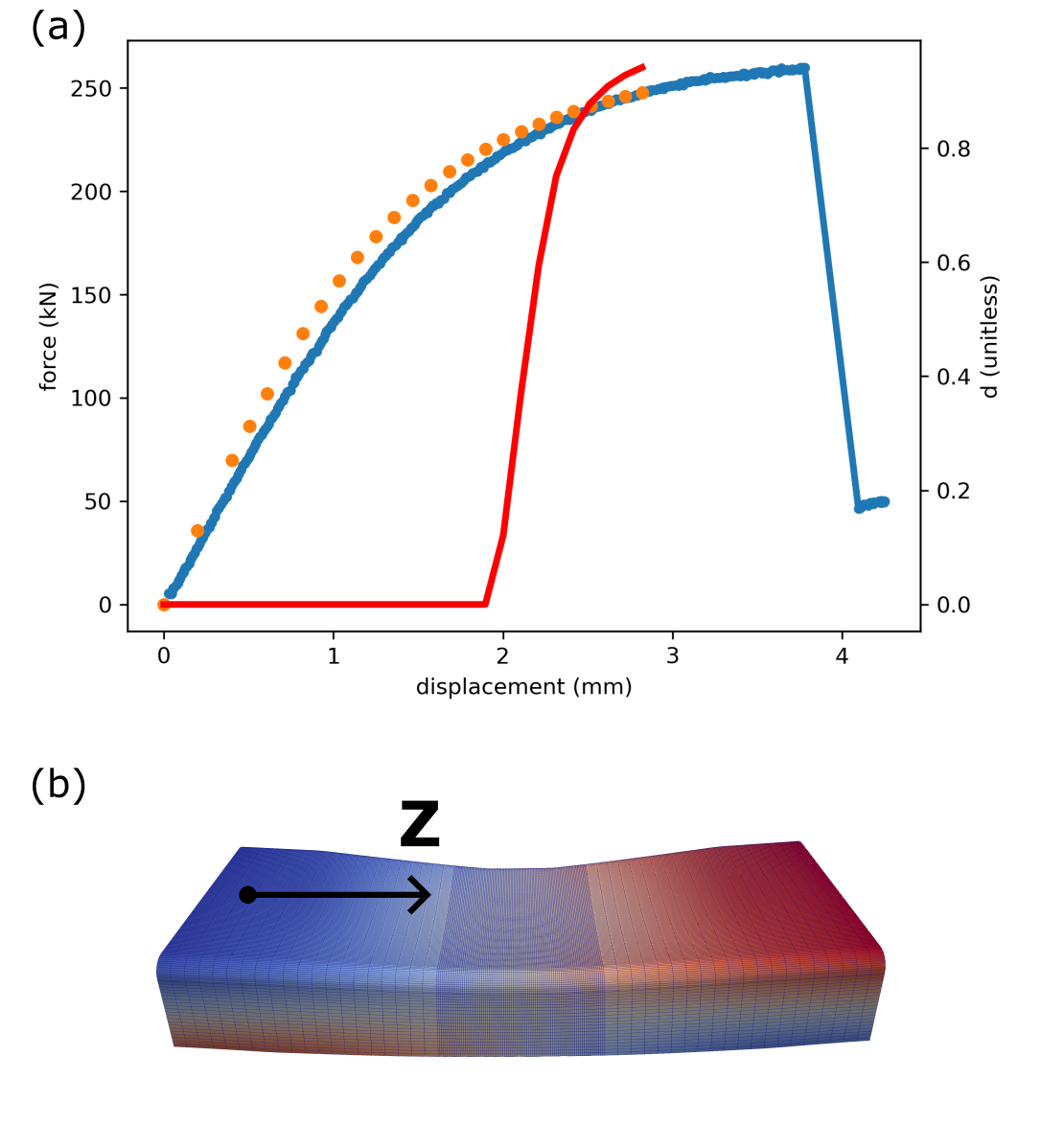}
    \caption{Direct comparison between our approach and the physical experiment. The load / displacement curves are plotted in (a) for the experimental output in blue and the NLMS-GFEM in orange. The maximum value of the cohesive damage variable is also plotted in red. The displacement used here, following the Z axis, is extracted from the Cspar top surface, near the compressed edge at a point located on (b).}
    \label{fig:calib}
\end{figure}

First in \Cref{fig:calib}, the comparison between the NL-MS-GFEM simulation and data from the physical experiment are presented. In both cases, the displacement along Z is extracted from the upper surface of the Cspar at a point near the compressed edge shown in \Cref{fig:calib}(b). In the experiment, the surface displacement was extracted using digital stereo image correlation (DIC)~\cite{hild2006digital, sutton2015recent} on the upper surface of the sample. 
%To do so, a tractable pattern is painted on the top surface of the sample. The deformation of the pattern is recorded by two cameras. Stereo DIC captures the in-plane and out-of-plane displacements (and deformation) of the surface. Therefore, 
In DIC, the 3D displacement of the top surface %is recorded, 
includes the buckling effect. This %experimental output 
is very relevant for assessing our approach to capture large displacement with nonlinear geometry. 
However, the experimental setup cannot capture the onset of internal damage, such as local delamination, the initial focus of this paper. In fact, the size of the sample (\Cref{fig:model_geom}) makes it challenging to capture volumetric information. The only visible experimental evidence of damage is the load drop (\Cref{fig:calib}(a)) at
%corresponding to 
the final failure of the sample. However, it is assumed that the local onset of damage occurs before the final failure. 

In this paper, delamination is assumed to be the dominant onset of damage and thus we choose to model only cohesive damage. In reality, most likely intra-ply damage also occurs, such as transverse cracking or fiber failure. Even if delamination is assumed to occur first, the final failure is a complex combination of several damage mechanisms. 
Even though intra-ply damage is not explicitly represented in our simulation, the unidirectional fiber composites criteria proposed by Hashin~\cite{hashin1980failure} are monitored. These criteria represent several failure mechanisms that occur within a laminated ply, i.e. fiber and matrix failures in compression and traction. Our model is not correct anymore when one of the Hashin criteria exceeds  a value of 1; then the corresponding failure mechanism should be considered in the simulation. Therefore, the Hashin criteria are used as a stopping criterion.

Since our objective is to capture the onset of damage, the comparison with the physical experiment is achieved up to the point at which the model failure mechanisms are activated. There is no direct comparison of our approach with the final experimental failure ($\delta>2.7$mm in~\Cref{fig:calib}). Therefore, our analysis focuses on the linear part of the curve (first tangent), the buckling of the structure (change of slope), and the onset of the first failure mechanism.

In the simulation presented in~\Cref{fig:calib}, only the boundary condition parameter $ecc$ (see~\Cref{tab:prop}) has been calibrated. The other values are taken from the literature. We observe a good correlation of our results with the experiment, both in the elastic regime (displacement $< 0.5$\,mm) and during buckling (displacement between  $0.5$\,mm and $2.0$\,mm). In addition, the activation of cohesive damage at $2.0$\,mm is credible, appearing after the buckling and before the final failure. 
A complete calibration of the model parameters is presented in \cite{Scarth1}. 

\begin{figure}[t]
    \centering
    \includegraphics[width=0.99\linewidth]{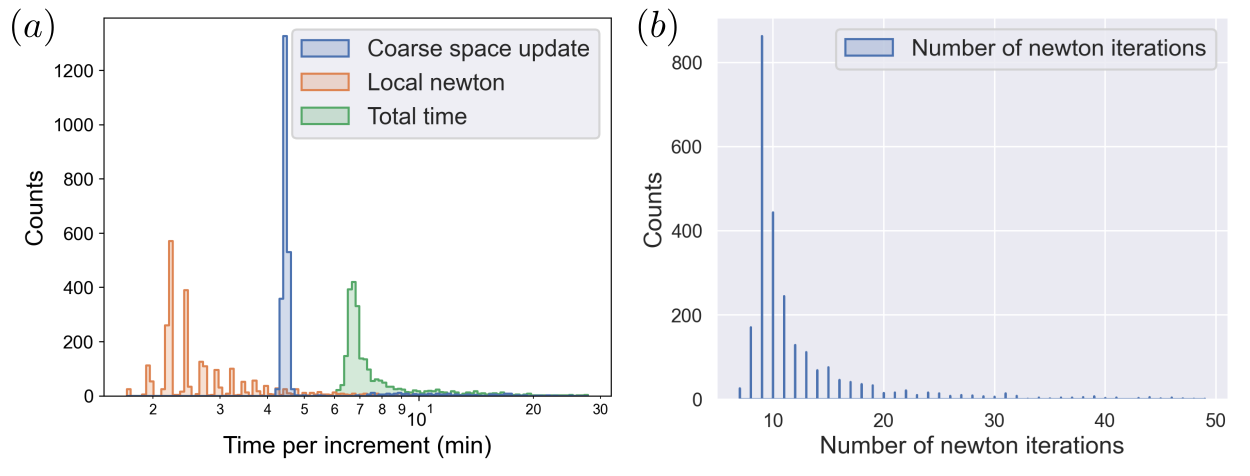}
    \caption{Empirical distribution of the time per load increment over $2687$ records in (a); shown are total time (green), coarse space update (blue) and Newton steps (orange). All increments have been considered, independently of the activated nonlinearities. The scale is in semi-log for clarity. The distribution of the number of Newton iterations per load increment is shown in (b).}
    \label{fig:timeperincr}
\end{figure}

This calibration process requires a large number of simulation runs, leading to the last aspect to be analysed here: the efficiency of the method to handle a $2M+$ DoF problem, its robustness and the cost of the individual components. A total of $160+$ simulations have been launched on the \emph{Hamilton8} HPC cluster at Durham University. 
Depending on the chosen uncertain parameter values, the nonlinear simulation requires more or less load steps. The number of (adaptively chosen) load steps varies between $6$ and $91$ with a mean of $18.7$ steps. Recall that at each load step an update of the coarse space and an inexact Newton-Raphson scheme are performed, as described in~\Cref{fig:architecture}. The mean time per increment over all $2687$ load steps in all simulations is $8.29$ minutes; the standard deviation is $3.57$ minutes. The distribution of this total time per increment is visualized in green in~\Cref{fig:timeperincr}(a) on a semi-log scale. The total time is further split into the time per coarse space update and the time for the Newton iteration in~\Cref{fig:timeperincr}(a), depicted in blue and orange, respectively. First, note that with an average of $4.5$ minutes the coarse space update requires roughly the same amount of time than the Newton iteration. This is remarkable and justifies the expensive eigensolves for computing the optimal local approximation spaces. The narrow distribution of the time taken to update the coarse space indicates the robustness of this method.  

The distribution of times for the Newton iteration is wider with a smaller median; it is multimodal depending on the number of Newton steps performed. Their statistics are shown in~\Cref{fig:timeperincr}(b). In the majority of cases, the number is low (less than 15), justifying the inexact Newton approach with coarse space updates only at the beginning. It very rarely exceeds $30$ iterations that can be attributed to complex nonlinearities. One remedy could be to update the coarse space when the number of Newton iterations exceeds a certain number, but the actually runtimes do not justify this. The coarse approximation space is kept sufficiently low-dimensional to remain negligible in terms of solving time. This economical coarse space ensures that the Newton iteration is globally faster than the coarse space update. 
Iterations over $10$ minutes correspond to challenging load steps that also finally converged after several decreases in the size of the load increment. In addition, it should be noted that external hardware traffic might have also adversely affected these timings. 

The mean total time per simulation of the $160+$ simulations was $2.6$ hours. 

\section{Conclusion}

We proposed a novel approach to solve large-scale nonlinear problems with strong multiscale behaviour. The approach is based on the MS-GFEM paradigm to construct an efficient approximation space, as well as the two-level Schwarz method to solve the problem. The approach is parallelized: the coarse space construction and the local Newton-Raphson iteration can be performed independently per subdomain. The method has been extensively detailed and illustrated. Complex nonlinear mechanisms, i.e. nonlinear geometry and a cohesive zone model, have been embedded in our modeling framework. Popular benchmark test cases have been used to validate the capability of our approach to perform simulations of such mechanisms. Finally, an application to a real aerospace structure, i.e. a large-DoF problem, has been performed, enabling a direct comparison between our simulation and a physical experiment. We obtained promising predictions in terms of both structural buckling and the onset of damage.\vspace{-1ex}

\paragraph{Perspectives \& improvements}

In~\Cref{sec:csparrealcase}, the dominant step in terms of computational cost has been identified to be the coarse space update. As we identified in~\Cref{sec:EVupdate}, there are several ways to reduce the need to recompute local generalized eigenproblems and therefore accelerate the simulation. 
First, domain decomposition could be optimized to identify identical subdomains, where the coarse space could be shared. We did not choose this option to keep the domain decomposition automatic, not problem specific, and our approach robust to any model geometry. 
Several other improvements, more suitable for our framework, are currently being investigated. 
(i) The generalized eigensolves (GE) could be improved. Currently, we solve each GE from scratch without taking into account the previously computed basis. When the load increment is small or the nonlinearity benign, the basis computed in the previous iteration is a good approximation for the new basis. If not directly reusable, they could provide a starting guess in an iterative method to find the updated eigenvectors.
(ii) A selective update of some eigenpairs could also be performed by only updating on a certain range of eigenvalues, reducing the computational burden.
(iii) Coarse space updates could be localized by avoiding GE on some subdomains, for instance not exposed to nonlinearities. 
%This will free up the processor assigned to the unupdated subdomain.
(iv) Without drastically modifying our implementation, the ``inexactness'' of the Newton scheme could be increased by updating only every $N>1$ load increments, with $N$ fixed a priori depending on the nonlinear behavior.

Following the work proposed in~\cite[Section 5.2]{seelinger2024democratizing}, the NL-MS-GFEM could be embedded into an offline/online framework. A parallel setup is used to compute the coarse system in several load increments. For each subdomain, a superbasis made of successive bases, concatenated all together, is saved into a database. This superbasis could be reduced using a principal component analysis. The generation of the superbasis for each subdomain forms the offline phase. Online, a small perturbation in the parameter space, such as a localized material defect, can be assessed with few subdomain basis updates and using precomputed superbasis in other subdomains. 

Despite the identified ways to improve the proposed method, the computational efficiency is already excellent. Our method will be integrated within an uncertainty quantification framework for two purposes. The first objective is to calibrate uncertain parameters. Complementing experimental data, it will allow an understanding of the model parameters and the characterization of the material used in the structure. Our developments can be smoothly integrated with a statistical code using the UM-bridge \cite{seelinger2024democratizing} framework. Numerical and experimental experiments will be fused to feed a data-based model mapping the parameter space extensively.

Finally, our material model library currently lacks intra-ply damage mechanisms to represent the composite laminate behavior as in~\cite{laurin2007multiscale}. Such nonlinearities will be integrated in DUNE, and the performance of the updated approach will be evaluated.

\section{Acknowledgement}

The research was supported by the UK Engineering and Physical Sciences Research Council (EPSRC) through the Program Grant: 'Certification of Design: Reshaping the Testing Pyramid' EP/S017038/1 (https://www.composites-certest.com/). This multidisciplinary project aims at developing new approaches to enable the design and certification of lighter, more cost- and fuel-efficient composite aerostructures. The funding received is gratefully acknowledged. This work used the facilities of the Hamilton HPC Service of Durham University.

%% The Appendices part is started with the command \appendix;
%% appendix sections are then done as normal sections
\appendix

% \section{Nonlinear geometry: a corotation framework implemented in \texttt{dune-composites}}
% \label{appendix:corotation}

\small

\bibliographystyle{elsarticle-num}
\bibliography{bibliography}

%% else use the following coding to input the bibitems directly in the
%% TeX file.

% \begin{thebibliography}{00}

% %% \bibitem{label}
% %% Text of bibliographic item

% \bibitem{}

% \end{thebibliography}

%%